\documentclass[11pt,a4paper]{amsart}

\usepackage[T1]{fontenc}
\usepackage{amsmath,amssymb,amsthm}
\usepackage[a4paper,margin=25mm]{geometry}
\usepackage{xcolor} 

\usepackage[colorlinks=true,linkcolor=blue,citecolor=blue]{hyperref}

\usepackage{graphicx}

\makeatletter
\renewcommand{\l@section}{%
  \@tocline{1}{6pt plus 2pt}{1pc}{}{\bfseries}}
\makeatother

\newtheorem{theorem}{Theorem}[section]
\newtheorem{proposition}[theorem]{Proposition}
\newtheorem{lemma}[theorem]{Lemma}
\newtheorem{corollary}[theorem]{Corollary}

\title[Polynomial Projection Constants]
{Gaussian and Hermite limits for polynomial \\projection constants}

\author[Andreas Defant]{Andreas Defant}
\address{Institut f\"ur Mathematik, Carl von Ossietzky Universit\"at Oldenburg,
26111 Oldenburg, Germany}
\email{defant@mathematik.uni-oldenburg.de}

\author[Mieczys\l{}aw Masty\l{}o]{Mieczys\l{}aw Masty\l{}o}
\address{Faculty of Mathematics and Computer Science, Adam Mickiewicz
University, 61-614 Pozna\'n, Poland}
\email{mieczyslaw.mastylo@amu.edu.pl}

\date{}

\begin{document}

\begin{abstract}
For fixed degree $d$ and $2\leq r\leq\infty$, the absolute projection
constants of the full homogeneous and tetrahedral polynomial spaces
on $\ell_r^n$, divided by the square roots of their respective
dimensions, converge to the same limit as $n\to\infty$. The limit is
independent of~$r$; it equals $\mathbb E|\mathrm{He}_d(G)|/\sqrt{d!}$
over $\mathbb R$ and $\mathbb E|Z|^d/\sqrt{d!}$ over $\mathbb C$,
where $G$ is a standard real Gaussian and $Z$ a standard circular
complex Gaussian with $\mathbb E|Z|^2=1$. The asymptotic formula extends to symmetric
sequence norms under a geometric condition.
On Euclidean spheres, the orthogonal projection onto the tetrahedral
space has the optimal leading constant for real scalars in degree two,
with relative error $O(1/n)$, whereas over $\mathbb C$ it fails to be
asymptotically minimal in every degree $d\geq2$.
The proofs combine trace certificates with controlled
complementary projections and a multiscale Gaussian construction
of projections on Euclidean spheres.
\end{abstract}

\maketitle
\pagestyle{plain}
\thispagestyle{plain}

\tableofcontents
\vspace{0.6em}

\section{Introduction}

A classical way to compute projection constants is Rudin's
averaging method \cite{Rudin1962}. If a compact group acts on a norming
set of a finite-dimensional space $X$ and the equivariant projection onto
$X$ is unique, then this projection is minimal; when the action is
transitive, its norm is given by an explicit kernel integral. Many sharp
results on polynomial projection constants rely on symmetry of this kind.
In the present paper we investigate what remains true when
transitivity or uniqueness of the equivariant projection is no longer
available. On the real cube, restriction to the vertices is isometric
on the tetrahedral space but not, in general, on the full homogeneous
space. On Euclidean spheres, the natural coordinate symmetry group
preserving the tetrahedral spaces does not act transitively, and the
orthogonal projection onto these spaces need not be asymptotically
minimal. On the
$\ell_r$-balls with $2<r<\infty$, the natural linear isometries do not act
transitively on the unit sphere.  In these settings, symmetry still guides
the constructions. The sharp upper bounds come from explicit projections,
and the matching lower bounds come from trace certificates.

The classical Kadets--Snobar theorem \cite{KadecSnobar} bounds the
absolute projection constant of a finite-dimensional Banach space by
the square root of its dimension. For polynomials of fixed degree
on $\ell_r^n$, this leads to two questions. What fraction of that
bound is attained as the number of variables tends to infinity?
Does it change when the monomials are restricted to products of
distinct variables?

For $2\leq r\leq\infty$, the full homogeneous and tetrahedral spaces
have the same leading coefficient. It is independent of $r$ and
depends on the scalar field. A Hermite polynomial of a standard
Gaussian gives the real coefficient, and a moment of a circular
Gaussian gives the complex one. The coincidence of the two limits
concerns the minimal projection norms. The fact that the dimensions
of the two spaces are asymptotically equal sets the common scale.

\subsection{The leading asymptotic term}
Let $\mathbb K$ be $\mathbb R$ or $\mathbb C$. Write
$\mathcal P_d(\ell_r^n(\mathbb K))$ for the space of $d$-homogeneous
polynomials with the supremum norm on the unit ball, and
$\mathcal T_d(\ell_r^n(\mathbb K))$ for the subspace generated by
the monomials in distinct variables. Over $\mathbb C$, the
polynomials are holomorphic. The notation and the definition of
the absolute projection constant $\lambda$ are collected in
Section~\ref{sec:background}.

In the complex case the order of growth for the full spaces was
established in \cite{DefantFrerick2011}. Estimates covering the
tetrahedral spaces in the relevant symmetric lattices were obtained
in \cite{LocalConstants2026}. For fixed $d$ and $2\leq r\leq\infty$,
these estimates give the scale $n^{d/2}$ for both complex families.
For $1\leq r<2$ the full complex spaces have the different scale
$n^{d(1-1/r)}$, up to constants depending on the degree
\cite{DefantFrerick2011,LocalConstants2026}. The result below
identifies the exact leading coefficient on the first scale.

Let $G$ be standard real Gaussian and let $Z$ be circular complex
Gaussian with $\mathbb E|Z|^2=1$. Write $\mathrm{He}_d$ for the
$d$th probabilists' Hermite polynomial and put
\begin{equation}\label{eq:constants}
 c_{\mathbb R,d}=\frac{\mathbb E|\mathrm{He}_d(G)|}{\sqrt{d!}},
 \quad
 c_{\mathbb C,d}=\frac{\mathbb E|Z|^d}{\sqrt{d!}}
 =\frac{\Gamma(1+d/2)}{\sqrt{d!}}.
\end{equation}

\begin{theorem}\label{thm:main}
Fix $d\geq1$, $2\leq r\leq\infty$, and
$\mathbb K\in\{\mathbb R,\mathbb C\}$. For either
$X_{d,n}=\mathcal P_d(\ell_r^n(\mathbb K))$ or
$X_{d,n}=\mathcal T_d(\ell_r^n(\mathbb K))$, one has
\begin{equation}\label{eq:leading-order}
 \lambda(X_{d,n})=
 \begin{cases}
 \displaystyle\frac{\mathbb E|\mathrm{He}_d(G)|}{d!}\,n^{d/2}
                    +o_{d,r}(n^{d/2}),&\mathbb K=\mathbb R,\\[5pt]
 \displaystyle\frac{\Gamma(1+d/2)}{d!}\,n^{d/2}
                    +o_{d,r}(n^{d/2}),&\mathbb K=\mathbb C.
 \end{cases}
\end{equation}
Equivalently, in terms of the dimension of the corresponding space,
\begin{equation}\label{eq:main-limit}
 \lim_{n\to\infty}
 \frac{\lambda(X_{d,n})}{\sqrt{\dim X_{d,n}}}
 =c_{\mathbb K,d}.
\end{equation}
The degree $d$ and exponent $r$ are fixed throughout these limits;
no convergence rate uniform as $r\downarrow2$, or uniform for
growing $d$, is asserted.
\end{theorem}

The dependence of the limiting constants on the degree is quite
different over the two scalar fields. By Larsson--Cohn
\cite[Theorem~2.1 and Remark~2.6]{LarssonCohn} and Stirling's formula,
respectively,
\[
 c_{\mathbb R,d}\sim\frac{2^{7/4}}{\pi^{5/4}}d^{-1/4},
 \quad
 c_{\mathbb C,d}\sim\left(\frac{\pi d}{2}\right)^{1/4}2^{-d/2}
 \quad \text{as\,\,\, $d\to\infty$.}
\]
These are asymptotics of the limiting constants themselves, not
joint asymptotics in degree and dimension.

Several sharp cases were already known. For fixed $d\geq2$, the
two complex polydisc limits and the full real spherical limit are given in
\cite[Theorems~2.1, 2.5 and~2.12]{Representation}.
The real tetrahedral cube limit follows from
\cite[Theorems~3.1 and~4.1]{BooleanCube}, and the full complex
spherical limit follows from the Ryll--Wojtaszczyk formula
\cite{RW,ComplexSphere}.
The new limits concern the full real homogeneous spaces on the cube,
the tetrahedral spaces on real and complex Euclidean spheres, and both
polynomial families over both fields for $2<r<\infty$.
For $d=1$, both families are isometric to $\ell_{r'}^n(\mathbb K)$,
where $1/r+1/r'=1$, and Theorem~\ref{thm:main} recovers the asymptotic
formula of K\"onig, Sch\"utt and Tomczak-Jaegermann
\cite{KonigSchuttTomczak1999} for $1\leq r'<2$, by an argument
independent of their proof.

\subsection{Ideas of the proof}

The polydisc and Boolean cube provide the starting point. Their
norming sets lead to Fourier and Walsh projections. On the full
real cube, a small complementary projection handles the
repeated-index monomials, and a Hermite-sign trace estimate gives
the matching lower bound.

The Euclidean sphere presents a different difficulty. An
absolutely summing norm transfers the sharp lower bound from an
ambient space with enough symmetries. Theorems~\ref{thm:quadratic-contrast}
and~\ref{thm:complex-orthogonal-nonminimal} show that the complex
orthogonal projection onto the tetrahedral space is not
asymptotically minimal in any degree $d\geq2$.
Thus symmetry alone need not identify an optimal
projection in the complex case. For the upper bound, we construct a projection by
averaging random pairs,
using one distribution of thinning scales for all coordinate
profiles on the sphere.

On the intermediate balls, scaled Fourier and Walsh projections
give the upper bounds. The lower bounds use Poisson averaging in
the complex case and a Hermite-sign estimate in the real case.
Both arguments exploit the small coordinates obtained after
Euclidean normalization. The final part identifies a geometric
condition under which the same comparison applies to more
general symmetric sequence norms.

\subsection{Background and notation}\label{sec:background}

For a multi-index $\alpha\in\mathbb N_0^n$, write
$|\alpha|=\sum_j\alpha_j$, $\alpha!=\prod_j\alpha_j!$, and
$z^\alpha=\prod_j z_j^{\alpha_j}$.
For $1\leq r\leq\infty$ and $n\geq d\geq1$, write
\[
 B_r^n(\mathbb K)=\{x\in\mathbb K^n:\|x\|_r\leq1\}.
\]
The tetrahedral space introduced above can be written as
\[
 \mathcal T_d(\ell_r^n(\mathbb K))
 =\operatorname{span}_{\mathbb K}
 \bigg\{\prod_{j\in A}x_j:A\subset\{1,\ldots,n\},\ |A|=d\bigg\}.
\]
The dimensions of the two polynomial spaces are
\begin{equation}\label{eq:dimensions}
 \dim\mathcal P_d(\ell_r^n(\mathbb K))=\binom{n+d-1}{d},
 \quad
 \dim\mathcal T_d(\ell_r^n(\mathbb K))=\binom nd.
\end{equation}

Given a subspace $X$ of a Banach space $Y$ over
$\mathbb K\in\{\mathbb R,\mathbb C\}$, its \emph{relative
projection constant} is defined by
\[
 \lambda(X,Y)
 :=\inf\{\|P\|:\ P\in\mathcal L(Y,X),\
                    P|_X=\operatorname{id}_X\}.
\]
The \emph{absolute projection constant} of $X$ is
\[
 \lambda(X):=\sup_Y\lambda(X,Y),
\]
where the supremum is taken over all Banach spaces $Y$
containing $X$ as an isometric copy.
A~fundamental reduction is that whenever a finite-dimensional
Banach space $X$ is realized isometrically as a subspace of
$C(K;\mathbb K)$, with $K$ compact Hausdorff, one has
\begin{equation}\label{eq:proj-definition}
 \lambda(X)=\lambda(X,C(K;\mathbb K)).
\end{equation}
Moreover, the infimum defining the relative projection constant
is attained by a so-called minimal projection.
For these and other basic facts on projection constants, see
\cite{WojtaszczykBook}.

We use the probabilists' Hermite polynomials, defined by
\begin{equation}\label{eq:hermite-generating}
 \exp(tz-t^2/2)=\sum_{k=0}^\infty\mathrm{He}_k(z)\frac{t^k}{k!}.
\end{equation}
The dimension bound of Kadets--Snobar is strict for each space of
dimension at least two \cite{KonigLewis1987}. There are nevertheless
sequences of finite-dimensional spaces for which the ratio of
the projection constant to the square root of the dimension
tends to one \cite{Konig1985}.

\section{Trace principles and Gaussian chaos}
\label{sec:tools}

We collect the tools needed in the subsequent sections,
combining trace and averaging arguments with combinatorial
and probabilistic estimates for Gaussian chaos.

\subsection{Three trace principles}

Rudin's averaging method makes a unique equivariant projection
minimal. When the acting group is transitive, the $L^2$-orthogonal
projection has norm
\[
 \lambda(E)=\int_K|k_E(x_0,y)|\,d\mu(y)
\]
if it is the unique equivariant projection onto $E$.
Here $k_E$ is its reproducing kernel and $\mu$ is the invariant
probability measure \cite{Rudin1962,Representation,RealSphere,ComplexSphere}.
 The random-pair construction requires neither
transitivity nor uniqueness of the equivariant projection.
It uses the scalar commutant condition on the target space,
in the enough-symmetries framework of \cite{GarlingGordon}. Trace methods for lower bounds
also appear in
\cite{ChalmersMetcalf90,ChalmersMetcalf94,Petras,LewickiMastylo2017}.

We distinguish three uses of the trace: the construction
of projections, comparison with a reference space having enough
symmetries, and lower bounds from $L^1$ domination estimates.

The first principle is a constructive random-pair formulation
of the classical relation between projection constants and
absolutely summing norms for spaces with enough symmetries
\cite{GarlingGordon}. The corresponding identity is recorded in
\eqref{eq:garling-gordon-identity} below.
Rather than averaging an already existing projection, we average
a trace-normalized operator. The scalar commutant assumption
then forces the resulting equivariant operator to be a projection.
Random pairs provide a convenient way of constructing such
operators with controlled norm, without assuming transitivity.

\begin{theorem}[Random-pair projection principle]
\label{thm:random-pair}
Let a compact group $G$ act continuously on a compact space $K$.
Let $E\subset C(K;\mathbb K)$ be a nonzero finite-dimensional
$G$-invariant space, and assume that every endomorphism of $E$
commuting with the group action is a scalar multiple of the
identity. Suppose that $(p,z)$ is a random pair taking values
in $E\times K$ with $\mathbb E\|p\|_\infty<\infty$ and
$\mathbb E[p(z)]\ne0$. Then
\begin{equation}\label{eq:random-pair-bound}
 \lambda(E)\leq
 \frac{\dim E}{|\mathbb E[p(z)]|}
 \sup_{w\in K}\mathbb E|p(w)|.
\end{equation}
The two components of the pair need not be independent, and
no transitivity of the $G$-action on $K$ is assumed.
\end{theorem}

\begin{proof}
For each pair $(p,z)$, the map $f\mapsto f(z)p$ is a
rank-one operator from $C(K;\mathbb K)$ into $E$.
Its restriction to $E$ has trace $p(z)$. This suggests
averaging these operators and normalizing the trace.
More precisely, for $f\in C(K;\mathbb K)$ put
\[
 (Qf)(w)=\frac{\dim E}{\mathbb E[p(z)]}\,
             \mathbb E[f(z)p(w)].
\]
Since $\mathbb E\|p\|_\infty<\infty$ and $E$ is
finite-dimensional, this defines a bounded linear map into
$E$. Moreover,
\[
 |(Qf)(w)|
 \leq\frac{\dim E}{|\mathbb E[p(z)]|}
      \|f\|_\infty\,\mathbb E|p(w)|,
\]
and hence
\[
 \|Q\|\leq
 \frac{\dim E}{|\mathbb E[p(z)]|}
 \sup_{w\in K}\mathbb E|p(w)|.
\]
By the rank-one trace formula and linearity of the trace,
\[
 \operatorname{tr}(Q|_E)
 =\frac{\dim E}{\mathbb E[p(z)]}\,
   \mathbb E\bigl[\operatorname{tr}(h\mapsto h(z)p)\bigr]
 =\dim E.
\]
Thus $Q$ has the correct trace, although it need not yet
be a projection.
We now average $Q$ over the group, setting
\[
 Pf=\int_G R_g Q R_g^{-1}f\,dg,
 \quad R_gf=f\circ g^{-1},
\]
where $dg$ denotes normalized Haar measure.
Since $E$ is $G$-invariant and each $R_g$ is an isometry,
the range of $P$ lies in $E$ and $\|P\|\leq\|Q\|$.
By Haar invariance, $P$ commutes with the group action.
Furthermore, conjugation preserves the trace on $E$, so
\[
 \operatorname{tr}(P|_E)
 =\int_G\operatorname{tr}
       \bigl((R_gQR_g^{-1})|_E\bigr)\,dg
 =\operatorname{tr}(Q|_E)=\dim E.
\]
The assumption on the commutant gives
$P|_E=c\operatorname{id}_E$ for some $c\in\mathbb K$.
Taking the trace yields $c\dim E=\dim E$, and hence $c=1$.
Thus $P$ is a projection onto $E$. By
\eqref{eq:proj-definition},
\[
 \lambda(E)=\lambda(E,C(K;\mathbb K))
 \leq\|P\|\leq\|Q\|,
\]
which proves \eqref{eq:random-pair-bound}.
\end{proof}

The point of \eqref{eq:random-pair-bound} is that the
denominator involves the value of the random polynomial $p$
at its coupled evaluation point $z$, whereas the numerator
involves the expected modulus at a fixed point $w$. For a
finitely supported random polynomial $p$, one can maximize the
denominator by choosing a norming point for each realization
and adjusting its scalar phase (or sign). In our applications,
however, a conveniently chosen explicit point already gives
an asymptotically sufficient diagonal value. The formulation
also supplies the projection itself.

The group averaging in the proof of Theorem~\ref{thm:random-pair}
can equivalently be carried out at the level of the random pair.
Indeed, let $g$ be Haar-distributed on $G$, independently of
$(p,z)$, and put
\[
 \widetilde p=R_gp,\quad \widetilde z=g\cdot z.
\]
Then
\[
 \widetilde p(\widetilde z)=p(z),
 \quad
 \mathbb E|\widetilde p(w)|
 =\int_G\mathbb E|p(g^{-1}\cdot w)|\,dg.
\]
Applying Theorem~\ref{thm:random-pair} to the symmetrized pair
$(\widetilde p,\widetilde z)$ gives
\[
 \lambda(E)\leq
 \frac{\dim E}{|\mathbb E[p(z)]|}
 \sup_{w\in K}\int_G
        \mathbb E|p(g^{-1}\cdot w)|\,dg.
\]
Thus symmetrization preserves the diagonal pairing and
replaces the expected modulus at a fixed point by its average
over the corresponding $G$-orbit. In particular, the numerator
in \eqref{eq:random-pair-bound} can only decrease.
If the law of $(p,z)$ is already $G$-invariant, the operator
$Q$ constructed in the proof is itself equivariant, and no
further averaging is needed.

The scalar commutant assumption in
Theorem~\ref{thm:random-pair} concerns only the representation
on $E$, not the multiplicity with which this representation
occurs in the ambient space $C(K;\mathbb K)$.
It ensures that every equivariant map from $C(K;\mathbb K)$
into $E$ restricts to a scalar multiple of the identity on $E$,
but does not rule out nonzero equivariant maps that vanish on $E$.
In particular, it does not imply uniqueness of an equivariant
projection onto $E$. Conversely,
uniqueness of the equivariant projection onto $E$
does not in general imply a scalar commutant: for example, the translation-invariant
space $\operatorname{span}_{\mathbb C}\{1,z\}\subset C(\mathbb T;\mathbb C)$
has a unique equivariant projection, but its commutant contains
all diagonal operators in the basis $\{1,z\}$.

This distinction is essential in our treatment of tetrahedral
polynomial spaces on Euclidean spheres, where the scalar commutant
condition holds but the orthogonal projection need not be minimal.

The following trace domination principle is an immediate
consequence of the classical trace duality for operator
ideal norms; see \cite[III.F.26]{WojtaszczykBook}.

\begin{lemma}\label{lem:trace-domination}
Let $K$ be a compact Hausdorff space, $E\subset C(K;\mathbb K)$
a finite-dimensional subspace, $A:E\to E$ linear, and $\mu$ a
Borel probability measure on $K$. If
\begin{equation*}
\|Af\|_\infty\leq C\int_K|f(y)|\,d\mu(y)
\quad(f\in E),
\end{equation*}
then
\begin{equation*}
|\operatorname{tr}A|\leq C\lambda(E).
\end{equation*}
The statement holds for both real and complex scalars.
\end{lemma}

\begin{proof}
Let $\pi_1$ denote the absolutely $1$-summing norm and
$\gamma_\infty$ the factorization norm through $L^\infty$-spaces.
By the assumed domination inequality, $A$ factors through the
canonical map $E\to L^1(\mu)$ (with the second map defined
on its image), with second factor of norm at most $C$.
The canonical map has absolutely $1$-summing norm at most one,
so $\pi_1(A)\leq C$.
Trace duality and the classical identity
$\gamma_\infty(\operatorname{id}_E)=\lambda(E)$ yield
\[
 |\operatorname{tr}A|
 \leq\pi_1(A)\gamma_\infty(\operatorname{id}_E)
 =\pi_1(A)\lambda(E)
 \leq C\lambda(E).
\]
\end{proof}

Under the scalar commutant assumption of Theorem~\ref{thm:random-pair},
one has the classical identity for spaces with enough symmetries
\cite{GarlingGordon}
\begin{equation}\label{eq:garling-gordon-identity}
 \lambda(E)\pi_1(\operatorname{id}_E)=\dim E.
\end{equation}
Indeed, trace duality gives
$\dim E\leq\pi_1(\operatorname{id}_E)\lambda(E)$.
Conversely, the definition of the absolutely $1$-summing norm gives
\[
 \pi_1(\operatorname{id}_E)
 =\sup_p\frac{\mathbb E\|p\|_\infty}
                 {\sup_{w\in K}\mathbb E|p(w)|},
\]
where the supremum is over nonzero finitely supported random
elements of $E$. Here the weak $\ell_1$-norm of a finite family
can be computed using point evaluations, since
\[
 \sup_{\varphi\in B_{E^*}}\sum_j|\varphi(p_j)|
 =\sup_{|\theta_j|=1}\Big\|\sum_j\theta_jp_j\Big\|_\infty
 =\sup_{w\in K}\sum_j|p_j(w)|.
\]
Choosing a norming point for each realization and adjusting its
phase or sign in Theorem~\ref{thm:random-pair} yields the reverse
inequality in \eqref{eq:garling-gordon-identity}. We retain the
random-pair formulation because it provides explicit projections
and does not require the exact norming points to be found.

 The dimension-ratio estimate for subspaces of spaces
with enough symmetries was used in our work on invariant matrix
spaces \cite[Proposition~6.7]{DefantMastyloMatrix}.
We record its isomorphic version, which will be used to obtain
lower bounds for tetrahedral spaces on Euclidean spheres.

\begin{proposition}[Reverse comparison]
\label{prop:reverse}
Let $E$ and $F$ be nonzero finite-dimensional Banach spaces over
the same scalar field, and suppose that $F$ has enough symmetries,
so that $\lambda(F)\pi_1(\operatorname{id}_F)=\dim F$.
If $J:E\to F$ is injective with distortion
$\Delta=\|J\|\|J^{-1}:J(E)\to E\|$, then
\begin{equation*}
 \lambda(E)\geq\frac{\dim E}{\Delta\dim F}\lambda(F).
\end{equation*}
\end{proposition}

\begin{proof}
The ideal property and injectivity of $\pi_1$ give
\[
 \pi_1(\operatorname{id}_E)
 \leq\Delta\,\pi_1(\operatorname{id}_F).
\]
Indeed, $J$ takes values in $J(E)$ and its $1$-summing norm is
unchanged when it is regarded as taking values in $F$.
The trace inequality applied to $\operatorname{id}_E$, followed
by \eqref{eq:garling-gordon-identity} on $F$, gives
\[
 \dim E\leq\lambda(E)\pi_1(\operatorname{id}_E)
 \leq\Delta\lambda(E)\frac{\dim F}{\lambda(F)}.
\]
This proves the asserted inequality.
\end{proof}

\subsection{Completing a symmetric projection by a small complement}
\label{subsec:rudinization}

When a polynomial space decomposes into two invariant subspaces
$E$ and $F$ of very different dimensions, a good projection onto
$E$ can be completed by a small projection onto $F$, provided the
two projections annihilate each other's ranges. The following
proposition uses group averaging to ensure this compatibility.

\begin{proposition}
\label{prop:rudinization}
Let $G$ be a compact group acting continuously on a compact
space $K$, and let $E,F\subset C(K;\mathbb K)$ be
finite-dimensional $G$-invariant subspaces with
$E\cap F=\{0\}$.
Assume that every $G$-equivariant linear map from $E$ to $F$
or from $F$ to $E$ is zero.

If $Q_E\colon C(K;\mathbb K)\to E$ is a $G$-equivariant
projection, then there exists a $G$-equivariant projection
$Q_F\colon C(K;\mathbb K)\to F$ such that
\[
Q_F|_E=0,
\quad
\|Q_F\|\leq\lambda(F).
\]
Consequently,
\[
\lambda(E\oplus F)\leq\|Q_E\|+\lambda(F).
\]
In particular, if $Q_E$ is minimal, then
\[
\lambda(E\oplus F)\leq\lambda(E)+\lambda(F).
\]

The assumption on equivariant maps is satisfied, for
example, if no irreducible $G$-subrepresentation of $E$
is equivalent to an irreducible $G$-subrepresentation
of $F$. This follows from complete reducibility
and Schur's lemma.
\end{proposition}

\begin{proof}
By \eqref{eq:proj-definition}, choose a minimal projection
$P_F:C(K;\mathbb K)\to F$ and average it over $G$:
\[
 Q_Ff=\int_G R_gP_FR_g^{-1}f\,dg,
 \quad R_gf=f\circ g^{-1}.
\]
Since $F$ is $G$-invariant, $Q_F$ is a projection onto $F$;
Haar invariance gives equivariance, and
$\|Q_F\|\leq\|P_F\|=\lambda(F)$. The restrictions
$Q_F|_E$ and $Q_E|_F$ are equivariant and hence vanish by
assumption. Thus $Q_E+Q_F$ takes values in $E\oplus F$ and
\[
 (Q_E+Q_F)(e+f)=e+f\quad(e\in E,\ f\in F).
\]
It is therefore a projection onto $E\oplus F$, and
\[
 \lambda(E\oplus F)\leq\|Q_E+Q_F\|
 \leq\|Q_E\|+\lambda(F).
\]
If $Q_E$ is minimal, the last expression equals
$\lambda(E)+\lambda(F)$.
\end{proof}

\subsection{Collisions in elementary symmetric polynomials}
For nonnegative numbers $t_1,\ldots,t_n$, write
\[
e_d(t_1,\ldots,t_n)
=\sum_{1\leq i_1<\cdots<i_d\leq n}t_{i_1}\cdots t_{i_d}.
\]
We use the conventions $e_0=1$ and $e_k=0$ for $k>n$.

The difference between powers and squarefree sums is controlled by the probability of a repeated index.

\begin{lemma}\label{lem:collision}
For every $d\geq2$ and $t_1,\ldots,t_n\geq0$,
\begin{equation*}
0\leq\Big(\sum_{j=1}^nt_j\Big)^d-d!e_d(t_1,\ldots,t_n)
\leq\binom d2\Big(\sum_{j=1}^nt_j\Big)^{d-2}
             \sum_{j=1}^nt_j^2.
\end{equation*}
In particular, if $u\in\mathbb K^n$ and $\|u\|_2=1$, then
\[
0\leq1-d!e_d(|u_1|^2,\ldots,|u_n|^2)
\leq\binom d2\sum_{j=1}^n|u_j|^4
\leq\binom d2\|u\|_\infty^2.
\]
\end{lemma}

\begin{proof}
Expanding $(\sum_jt_j)^d$ amounts to summing over ordered
$d$-tuples of indices. The contribution from tuples with distinct
entries is exactly $d!e_d(t)$. Every other tuple contains a repeated
pair of positions. For each of the $\binom d2$ possible pairs,
forcing those two indices to agree gives a sum of products equal to
$(\sum_jt_j^2)(\sum_jt_j)^{d-2}$. The union bound for nonnegative
terms gives the first assertion. The specialization follows by
setting $t_j=|u_j|^2$.
\end{proof}

The following lemma is a standard consequence of the
Lindeberg--Feller central limit theorem and convergence
of expectations under uniform integrability; see, for
example, \cite[Theorem 3.5]{Billingsley1999} for the
latter. We include a proof to make the uniformity in
the coefficient vectors explicit.

\begin{lemma}
\label{lem:uniform-gaussian-expectation}
For each $n\geq1$, let $\varepsilon_1,\ldots,\varepsilon_n$
be the Rademacher variables on $\{-1,1\}^n$, and let
$\gamma_1,\ldots,\gamma_n$ be the Steinhaus variables on
$\mathbb T^n$, both groups being equipped with normalized
Haar measure. In each case the variables are the coordinate
functions. For $u\in\mathbb K^n$ with $\|u\|_2=1$, put
\[
 S_u=
 \begin{cases}
  \displaystyle\sum_{j=1}^n u_j\varepsilon_j,
       & \mathbb K=\mathbb R,\\[6pt]
  \displaystyle\sum_{j=1}^n u_j\gamma_j,
       & \mathbb K=\mathbb C.
 \end{cases}
\]
Write $G_{\mathbb K}$ for the corresponding standard Gaussian
variable, normalized by $\mathbb E|G_{\mathbb K}|^2=1$.
If $\Phi:\mathbb K\to\mathbb C$ is measurable, is continuous
outside a set of Gaussian measure zero, and satisfies
$|\Phi(z)|\leq C(1+|z|^q)$ for fixed $C,q$, then
\[
 \lim_{\delta\downarrow0}
 \sup_{\substack{n\geq1,\,u\in\mathbb K^n\\\|u\|_2=1,\,\|u\|_\infty\leq\delta}}
 \left|\mathbb E\Phi(S_u)-\mathbb E\Phi(G_{\mathbb K})\right|=0.
\]
\end{lemma}
\begin{proof}
For any sequence of unit vectors with $\|u\|_\infty\to0$,
the real or two-dimensional Lindeberg theorem gives
$S_u\Rightarrow G_{\mathbb K}$. Khintchine's inequality,
respectively the Steinhaus moment bound, gives uniform moments of
every fixed finite order. Truncating $\Phi$ outside a large ball,
then using its Gaussian-almost-everywhere continuity and convergence
in distribution, proves convergence of expectations; the truncation error is uniformly small: choosing an integer
$p>q$ and using the uniform $p$-moment bound, Markov's inequality
gives $\mathbb E[(1+|S_u|^q)\mathbf 1_{\{|S_u|>R\}}]
=O(R^{-p}+R^{q-p})$ independently of $u$ and $n$.
The Gaussian tail is treated in the same way. If the displayed supremum
did not tend to zero, vectors contradicting the sequential
conclusion could be chosen. This proves dimension-uniformity.
\end{proof}

\subsection{A common Gaussian-chaos approximation}
The following calculation contains the shared real and complex part of
the flat-profile estimates. The transfer from Gaussian variables to
Rademacher and Steinhaus variables is a separate step and will be
performed where those models arise.

Let $g_1,\ldots,g_n$ be independent standard Gaussian variables over
$\mathbb K$, with real variance one when $\mathbb K=\mathbb R$ and
$\mathbb E|g_j|^2=1$ when $\mathbb K=\mathbb C$. For $u\in\mathbb K^n$
with $\|u\|_2=1$, put
\[
S_u=\sum_{j=1}^nu_jg_j,
\quad
V_{d,u}=\sum_{|A|=d}\prod_{j\in A}u_jg_j.
\]
Here $S_u$ is standard Gaussian over the corresponding field.

\begin{proposition}\label{prop:gaussian-chaos}
For each fixed $d\geq1$ and $\|u\|_2=1$,
\begin{equation}\label{eq:gaussian-chaos}
\mathbb E\left|
V_{d,u}-\frac{\mathcal W_d(S_u)}{d!}\right|^2
=\frac{1}{d!}\big(1-d!e_d(|u_1|^2,\ldots,|u_n|^2)\big),
\end{equation}
where
\[
\mathcal W_d(S_u)=
\begin{cases}
\mathrm{He}_d(S_u),&\mathbb K=\mathbb R,\\
S_u^d,&\mathbb K=\mathbb C.
\end{cases}
\]
Consequently, for $d\geq2$,
\begin{equation*}
\bigg|\mathbb E|V_{d,u}|-
\frac{\mathbb E|\mathcal W_d(S_u)|}{d!}\bigg|
\leq\bigg(\frac{\binom d2}{d!}\bigg)^{1/2}
         \Big(\sum_{j=1}^n|u_j|^4\Big)^{1/2}.
\end{equation*}
For $d=1$, the two random variables in \eqref{eq:gaussian-chaos}
are identical. Thus the $L^1$ error tends to zero uniformly as
$\|u\|_\infty\to0$, in either scalar field.
\end{proposition}

\begin{proof}
In the real case the generating identity
\eqref{eq:hermite-generating}, applied to $S_u$, gives the
multivariate Hermite expansion
\[
\frac{\mathrm{He}_d(S_u)}{d!}
=\sum_{|\alpha|=d}\frac{u^\alpha}{\alpha!}
            \prod_{j=1}^n\mathrm{He}_{\alpha_j}(g_j).
\]
Different multi-indices give orthogonal terms in Gaussian $L^2$,
and the sum of terms indexed by $\alpha_j\in\{0,1\}$ is exactly
$V_{d,u}$. In the complex case the multinomial formula yields
\[
\frac{S_u^d}{d!}
=\sum_{|\alpha|=d}\frac{u^\alpha}{\alpha!}g^\alpha.
\]
These monomials are again mutually orthogonal in complex Gaussian
$L^2$, because circular Gaussian moments satisfy
$\mathbb E(g^a\overline{g}^{\,b})=0$ for $a\ne b$.
The squarefree part is $V_{d,u}$ in both cases.

The orthogonality and the Gaussian normalization give
\[
\mathbb E|\mathcal W_d(S_u)|^2=d!,
\quad
\mathbb E|V_{d,u}|^2
     =e_d(|u_1|^2,\ldots,|u_n|^2).
\]
Pythagoras therefore proves \eqref{eq:gaussian-chaos}.
Finally, $||a|-|b||\leq|a-b|$, Cauchy--Schwarz, and
Lemma~\ref{lem:collision} give the stated error bound.
\end{proof}

The comparison takes place in Gaussian $L^2$; its use for
Rademacher and Steinhaus variables requires the Walsh and Fourier
approximations proved below.

\section{The complex polydisc: exact Fourier projections}
\label{sec:polydisc}

The complex polydisc is the most transparent instance of the
symmetry method in the present paper.  Its distinguished boundary
$\mathbb T^n$ is a compact abelian group acting transitively on
itself; moreover, the maximum-modulus principle says that restriction
to $\mathbb T^n$ preserves the supremum norm of every holomorphic
polynomial on $B_\infty^n(\mathbb C)$.  Thus, unlike the Euclidean
sphere considered later, the relevant norming set is already a
homogeneous compact group.

In this section we use either of the following two sets of
multi-indices
\begin{equation}\label{eq:torus-index-sets}
 I=\{\alpha\in\mathbb N_0^n:|\alpha|=d\},
 \quad\text{or}\quad
 I=\{\alpha\in\{0,1\}^n:|\alpha|=d\}.
\end{equation}
The corresponding subspace of $C(\mathbb T^n;\mathbb C)$ is the
restriction of $\mathcal P_d(\ell_\infty^n(\mathbb C))$ or
$\mathcal T_d(\ell_\infty^n(\mathbb C))$, respectively.
We recall the exact Fourier-projection formula from Rudin's
classical averaging method \cite{Rudin1962}; the short argument below is
included to make visible the feature that disappears when we turn
to the real cube.

\begin{proposition}
\label{prop:polydisc-fourier}
For either index set $I$ in \eqref{eq:torus-index-sets}, put
\[
 X_I=\operatorname{span}\{z^\alpha:\alpha\in I\}
 \subset C(\mathbb T^n;\mathbb C).
\]
With $\gamma=(\gamma_1,\ldots,\gamma_n)$ denoting the Steinhaus coordinate vector on $\mathbb T^n$, we have
\begin{equation*}
 \lambda(X_I,C(\mathbb T^n;\mathbb C))
 =\int_{\mathbb T^n}\Big|\sum_{\alpha\in I}\gamma^\alpha\Big|\,d\gamma.
\end{equation*}
By \eqref{eq:proj-definition} and the maximum modulus principle,
the same formula gives the absolute projection constant of the
corresponding polynomial space on $B_\infty^n(\mathbb C)$.
\end{proposition}

\begin{proof}
By Rudin's averaging theorem \cite{Rudin1962}, it suffices to
consider translation-equivariant projections. Such a projection
is unique: on each character it must act as the identity if the
character belongs to the range and as zero otherwise, and
trigonometric polynomials are dense in $C(\mathbb T^n;\mathbb C)$.
The canonical projection is therefore the Fourier multiplier
\[
 (Q_I f)(z)=\int_{\mathbb T^n}f(\gamma)
       \sum_{\alpha\in I}z^\alpha\overline{\gamma^\alpha}\,d\gamma.
\]
The distinct characters $\gamma^\alpha$ make this a projection by
Fourier orthogonality, and Haar invariance gives
\[
 \|Q_I\|=\sup_{z\in\mathbb T^n}
 \int_{\mathbb T^n}\Big|\sum_{\alpha\in I}
       z^\alpha\overline{\gamma^\alpha}\Big|\,d\gamma
 =\int_{\mathbb T^n}\Big|\sum_{\alpha\in I}\gamma^\alpha\Big|\,d\gamma.
\]
By averaging and uniqueness, this norm is the projection constant.  The maximum-modulus principle provides the
isometric identification with the corresponding polynomial space
on the polydisc.
\end{proof}

The fixed-degree asymptotics of these Fourier-projection norms
are known for both monomial families.

\begin{theorem}
\label{thm:polydisc}
For each fixed $d\geq1$, and for
$X_{d,n}=\mathcal P_d(\ell_\infty^n(\mathbb C))$ or
$X_{d,n}=\mathcal T_d(\ell_\infty^n(\mathbb C))$,
\begin{equation*}
 \lambda(X_{d,n})
 =\frac{\Gamma(1+d/2)}{d!}\,n^{d/2}+o_d(n^{d/2}),
 \quad
 \lim_{n\to\infty}\frac{\lambda(X_{d,n})}
                        {\sqrt{\dim X_{d,n}}}
 =\frac{\Gamma(1+d/2)}{\sqrt{d!}}.
\end{equation*}
\end{theorem}

\begin{proof}
These asymptotics were proved in
\cite[Theorems~2.1 and~2.5]{Representation}. They also follow
from the flat-profile estimate used later in this paper.
Indeed, Proposition~\ref{prop:polydisc-fourier} and
Lemma~\ref{lem:intermediate-complex-flat}, applied to the flat unit
vector $u=n^{-1/2}(1,\ldots,1)$, give
\[
 \lambda(X_{d,n})=n^{d/2}\mathbb E_\gamma
 \Big|\sum_{\alpha\in I}u^\alpha\gamma^\alpha\Big|
 =\frac{\Gamma(1+d/2)}{d!}n^{d/2}+o_d(n^{d/2}).
\]
The dimension asymptotics in \eqref{eq:dimensions} give the
normalized limit. The proof of the flat-profile estimate is
independent of this theorem.
\end{proof}

\section{The real cube: symmetry and a controlled complement}
\label{sec:cube-complement}

The passage from the complex polydisc to the real cube changes the
role of symmetry.
The complex polydisc has the homogeneous, norm-determining boundary
$\mathbb T^n$; the real cube $[-1,1]^n$ itself admits no transitive
action by homeomorphisms, since its interior and boundary are
topologically distinct. Its vertices do form the compact Boolean
group, but restriction to them is an isometry on the tetrahedral
space, not on the full homogeneous space (for $d\geq2$).
Indeed, the tetrahedral polynomials are affine in each variable
separately, so their supremum norm on the cube is attained at a
vertex. For $d\geq2$, the nonzero $d$-homogeneous polynomial
$x_1^{d-2}(x_1^2-x_2^2)$ vanishes at every vertex. More generally, restriction to the
vertices retains only the parity of each exponent of a monomial.
Thus the Fourier method still governs the tetrahedral component,
while the other monomials require a controlled projection and an
independent lower-bound certificate. We shall see that these
additional steps leave the leading Hermite asymptotic unchanged.

\subsection{The Walsh projection and a controlled complement}
\label{subsec:walsh-complement}

The tetrahedral Walsh result is available from
\cite[Theorems~3.1 and~4.1]{BooleanCube}. We next give the
complementary-projection argument in a form that works not only on
the cube but on every real $\ell_r$ ball with $2\leq r\leq\infty$.
For $2<r\leq\infty$, it will be combined with a sharp bound for the
tetrahedral projection and a separate Hermite-sign lower
certificate.

Write $\varepsilon=(\varepsilon_1,\ldots,\varepsilon_n)$ for the Rademacher coordinate vector on $\{-1,1\}^n$ with normalized Haar measure.
For $x=(x_1,\ldots,x_n)\in\mathbb R^n$ put
\[
e_d(x\cdot\varepsilon)
=\sum_{|A|=d}\prod_{j\in A}x_j\varepsilon_j.
\]
The dot in $x\cdot\varepsilon$ denotes coordinatewise multiplication,
not a scalar product. The scaled Boolean set
$n^{-1/r}\{-1,1\}^n$ lies in the unit sphere of $\ell_r^n$.
On $B_r^n(\mathbb R)$ define
\begin{equation}\label{eq:walsh-projection}
(Q_{r,n}f)(x)=n^{d/r}\,
\mathbb E_{\varepsilon}\!
\left[f(n^{-1/r}\varepsilon)e_d(x\cdot\varepsilon)\right],
\end{equation}
with the convention $n^{-1/\infty}=1$. Equivalently, writing
$x_A=\prod_{j\in A}x_j$ and
$\varepsilon_A=\prod_{j\in A}\varepsilon_j$, we have
\[
Q_{r,n}f
=n^{d/r}\sum_{|A|=d}
  \mathbb E_\varepsilon
  [f(n^{-1/r}\varepsilon)\varepsilon_A]\,x_A.
\]
Thus $Q_{r,n}$ extracts the Walsh coefficients of order $d$
of the restriction of $f$ to the scaled Boolean set and
extends the resulting Walsh polynomial multilinearly.
The factor $n^{d/r}$ compensates for the scaling of the
degree-$d$ monomials.

\begin{lemma}\label{lem:walsh-projection}
The map $Q_{r,n}$ is a projection from
$C(B_r^n(\mathbb R);\mathbb R)$ onto
$\mathcal T_d(\ell_r^n(\mathbb R))$. It fixes every tetrahedral
monomial and annihilates every non-tetrahedral homogeneous monomial
of degree $d$. Its norm is
\begin{equation}\label{eq:walsh-projection-norm}
\|Q_{r,n}\|=n^{d/r}\sup_{x\in B_r^n(\mathbb R)}
                  \mathbb E_\varepsilon|e_d(x\cdot\varepsilon)|.
\end{equation}
\end{lemma}

\begin{proof}
The expansion above shows that $Q_{r,n}f$ is tetrahedral.
For a monomial $x^\alpha$ of total degree $d$, let
$A(\alpha)$ be the set of indices at which $\alpha_j$ is odd.
On the scaled Boolean set one has
\[
(n^{-1/r}\varepsilon)^\alpha
     =n^{-d/r}\varepsilon_{A(\alpha)}.
\]
Consequently,
\[
Q_{r,n}x^\alpha
=\sum_{|B|=d}x_B\,
  \mathbb E_\varepsilon
  [\varepsilon_{A(\alpha)}\varepsilon_B].
\]
By Walsh orthogonality, the expectation is zero unless
$B=A(\alpha)$, in which case it equals one. Hence
$Q_{r,n}x^\alpha$ vanishes unless $|A(\alpha)|=d$.
Since $|\alpha|=d$, the latter condition is equivalent to
$\alpha$ being squarefree, and in this case
$Q_{r,n}x^\alpha=x^\alpha$. Thus $Q_{r,n}$ is the identity on
the tetrahedral space and annihilates all the remaining
degree-$d$ monomials, proving the projection assertions.

The displayed expression in \eqref{eq:walsh-projection-norm}
is an upper bound on the norm by the definition of $Q_{r,n}$.
For the reverse inequality, fix $x\in B_r^n(\mathbb R)$.
Prescribe the values
$\operatorname{sgn}e_d(x\cdot\varepsilon)$ on the finite set
$n^{-1/r}\{-1,1\}^n$ and extend them to a continuous real function
$f_x$ on $B_r^n(\mathbb R)$ with $\|f_x\|_\infty\leq1$.
Then
\[
(Q_{r,n}f_x)(x)
=n^{d/r}\mathbb E_\varepsilon|e_d(x\cdot\varepsilon)|.
\]
Taking the supremum over $x$ gives the reverse bound.
\end{proof}

For a multi-index $\alpha$, its odd support $A(\alpha)$ satisfies
$|A(\alpha)|\equiv d\pmod2$. More precisely, every degree-$d$
monomial has the unique form
\[
x^\alpha=x_Ax^{2\beta},
\quad |A|+2|\beta|=d,
\]
where $A=A(\alpha)$. The tetrahedral monomials correspond
precisely to $\beta=0$, while all other monomials have
$|A|\leq d-2$. Accordingly, write
\[
\mathcal P_d(\ell_r^n(\mathbb R))
  =\mathcal T_d(\ell_r^n(\mathbb R))\oplus F_{d,n},
\]
where $F_{d,n}$ is the span of the non-tetrahedral degree-$d$
monomials. By \eqref{eq:dimensions},
\begin{equation*}
\dim F_{d,n}
=\binom{n+d-1}{d}-\binom nd=O_d(n^{d-1}).
\end{equation*}

The point is that the smaller dimension of $F_{d,n}$ gives a
projection of asymptotically negligible norm, but does not by
itself ensure that this projection is compatible with $Q_{r,n}$.
The separation of the two summands by their sign characters
provides the required compatibility without increasing the norm.

\begin{proposition}
\label{prop:real-complement}
For every $2\leq r\leq\infty$ there exists a projection
$P_F:C(B_r^n(\mathbb R);\mathbb R)\to F_{d,n}$ satisfying
\[
P_F|_{\mathcal T_d}=0,
\quad
\|P_F\|\leq\sqrt{\dim F_{d,n}}
                  =O_d(n^{(d-1)/2}).
\]
Consequently, for every $2\leq r\leq\infty$,
\begin{equation}\label{eq:complement-upper}
\lambda\bigl(\mathcal P_d(\ell_r^n(\mathbb R))\bigr)
\leq\|Q_{r,n}\|+O_d(n^{(d-1)/2}).
\end{equation}
\end{proposition}

The estimate \eqref{eq:complement-upper} also holds at $r=2$,
although there the Walsh projection $Q_{2,n}$ need not have
the sharp spherical leading norm.  Indeed, for $d=2$,
the point $x=2^{-1/2}(1,1,0,\ldots,0)$ in
\eqref{eq:walsh-projection-norm} gives $\|Q_{2,n}\|\geq n/2$,
whereas the sharp leading term in Theorem~\ref{thm:euclidean-tetra}
is $n\mathbb E|G^2-1|/2<n/2$. That endpoint is handled
separately in Section~\ref{sec:euclidean}.

\begin{proof}
For $d=1$ the complement is zero, so assume $d\geq2$.
By the Kadets--Snobar theorem \cite{KadecSnobar} and the bound on $\dim F_{d,n}$ above,
\[
 \lambda(F_{d,n})\leq\sqrt{\dim F_{d,n}}
 =O_d(n^{(d-1)/2}).
\]
For the coordinate sign group $G=\{-1,1\}^n$, acting by
$R_\eta f(x)=f(\eta_1x_1,\ldots,\eta_nx_n)$, we have
\[
 R_\eta x^\alpha=\chi_{A(\alpha)}(\eta)x^\alpha,
 \quad \chi_A(\eta)=\prod_{j\in A}\eta_j.
\]
The characters occurring in the tetrahedral space have
$|A|=d$, whereas those occurring in $F_{d,n}$ have
$|A|\leq d-2$. Since equivariant maps preserve character
subspaces, there are no nonzero equivariant maps between
these two spaces in either direction.

The projection $Q_{r,n}$ is $G$-equivariant by
\eqref{eq:walsh-projection}, after changing the integration
variable $\varepsilon$ to $\eta\varepsilon$.
Proposition~\ref{prop:rudinization} therefore supplies the
required projection $P_F$ with
$\|P_F\|\leq\lambda(F_{d,n})\leq\sqrt{\dim F_{d,n}}$,
and gives \eqref{eq:complement-upper}.
\end{proof}

This is an upper comparison only: absolute projection constants
are not monotone under the relevant subspace inclusion. In
particular, the small dimension of the complement and the
agreement of the leading dimensions do not provide a matching
lower bound for the full homogeneous space. The latter requires
the Hermite-sign trace certificate below.

\subsection{The sharp lower bound: a Hermite-sign trace certificate}
\label{subsec:cube-certificate}

We now finish the real cubical argument. Throughout this subsection
$K_n=[-1,1]^n$ and
$X_{d,n}=\mathcal P_d(\ell_\infty^n(\mathbb R))$. The argument also applies when $d=1$, when only the first
Walsh level occurs. We write
$\mathbb E_\varepsilon$ for integration against normalized counting
measure on $\{-1,1\}^n$.

Put
\[
 \psi_d(t)=\operatorname{sgn}\mathrm{He}_d(t),\quad
 m_k=\mathbb E\bigl[\psi_d(G)\mathrm{He}_k(G)\bigr]
 \quad(k\geq0),
\]
where $G$ is a standard real Gaussian and $\operatorname{sgn}(0)=0$.
In particular,
\begin{equation}\label{eq:cube-hermite-moments}
 m_d=\mathbb E|\mathrm{He}_d(G)|>0,\quad
 \sum_{k=0}^\infty\frac{m_k^2}{k!}=1,
 \quad m_k=0\quad\text{if }k\not\equiv d\pmod2.
\end{equation}
The second equality is Hermite Parseval: $\psi_d(G)^2=1$ almost surely,
and $\mathrm{He}_k/\sqrt{k!}$ is a complete orthonormal system in
Gaussian $L^2$. The sign function is thus useful not only because
$m_d$ is the desired leading constant, but because all its Hermite
coefficients form a square-summable sequence of total mass one.

\begin{lemma}
\label{lem:cube-L1-L2}
For every Walsh polynomial $h$ of degree at most $d$,
\[
 \|h\|_2\leq3^d\|h\|_1.
\]
\end{lemma}

\begin{proof}
Bonami's hypercontractive inequality \cite{Bonami,Beckner} gives
$\|h\|_4\leq3^{d/2}\|h\|_2$. Interpolating $L^2$ between
$L^1$ and $L^4$ yields
$\|h\|_2\leq\|h\|_1^{1/3}\|h\|_4^{2/3}$;
substitution proves the claim. The constant is independent of
$n$ and of the number of Walsh coefficients.
\end{proof}

The next two statements convert the Gaussian Hermite expansion into
uniform information about Walsh coefficients. They are the
probabilistic core of the certificate.
For a unit vector $u\in\mathbb R^n$, put
\[
 S_u=\sum_{j=1}^n u_j\varepsilon_j,\quad
 V_{k,u}=\sum_{|A|=k}u_A\varepsilon_A,
 \quad u_A=\prod_{j\in A}u_j,
\]
with $V_{0,u}=1$ and $V_{k,u}=0$ if $k>n$.

\begin{lemma}
\label{lem:cube-rademacher-hermite}
For every fixed $k\geq0$, there is $C_k<\infty$ such that, in
every dimension $n$ and for every $\|u\|_2=1$,
\begin{equation*}
 \biggl\|V_{k,u}-\frac{\mathrm{He}_k(S_u)}{k!}\biggr\|_2
 \leq C_k\|u\|_\infty^2.
\end{equation*}
Moreover,
\[
 \|V_{k,u}\|_2^2=e_k(u_1^2,\ldots,u_n^2),\quad
 \frac{1-\binom{k}{2}\|u\|_\infty^2}{k!}
 \leq \|V_{k,u}\|_2^2\leq\frac1{k!}.
\]
\end{lemma}

\begin{proof}
The identity for the variance follows immediately from Walsh
orthogonality; the inequalities then follow from the collision
bound, Lemma~\ref{lem:collision}, since
$\sum_j u_j^4\leq\|u\|_\infty^2$.

For the approximation, work with formal power series in $t$. Put
$p_j=\sum_i u_i^j\varepsilon_i^j$. Since $\|u\|_2=1$ and
$\varepsilon_i^2=1$, we have $p_1=S_u$ and $p_2=1$. Expanding
$\log(1+t u_i\varepsilon_i)$ gives
\begin{align*}
 \sum_{k\geq0}V_{k,u}t^k
 &=\prod_{i=1}^n(1+t u_i\varepsilon_i)\\
 &=\exp(tS_u-t^2/2)
   \exp\bigg(\sum_{j\geq3}\frac{(-1)^{j+1}}j p_jt^j\bigg).
\end{align*}
The first factor is the generating function of the Hermite
polynomials,
\[
 \exp(tS_u-t^2/2)
 =\sum_{k\geq0}\frac{\mathrm{He}_k(S_u)}{k!}t^k.
\]
Thus the approximation amounts to controlling the coefficients
of the second factor.
We claim that for each fixed $j\geq3$ and $1\leq q<\infty$,
\begin{equation}\label{eq:cube-powersums}
 \|p_j\|_q\leq C_{j,q}\|u\|_\infty^2.
\end{equation}
For even $j\geq4$, $p_j=\sum_i u_i^j$ is deterministic and
\[
 \|p_j\|_q=|p_j|
 \leq\|u\|_\infty^{j-2}\sum_i u_i^2
 =\|u\|_\infty^{j-2}.
\]
For odd $j\geq3$, we have
$p_j=\sum_i u_i^j\varepsilon_i$, and Khintchine's inequality gives
\[
 \|p_j\|_q
 \leq C_q\Big(\sum_i|u_i|^{2j}\Big)^{1/2}
 \leq C_q\|u\|_\infty^{j-1}
          \Big(\sum_i u_i^2\Big)^{1/2}
 =C_q\|u\|_\infty^{j-1}.
\]
Since $\|u\|_\infty\leq1$, and the exponents $j-2$ and $j-1$
are at least two in the respective cases, both bounds imply
\eqref{eq:cube-powersums}.

Write the second exponential as
\[
 \exp\bigg(\sum_{j\geq3}\frac{(-1)^{j+1}}j p_jt^j\bigg)
 =\sum_{\ell\geq0}b_\ell t^\ell.
\]
Then $b_0=1$, $b_1=b_2=0$, and, for each fixed $\ell\geq3$,
$b_\ell$ is a finite linear combination of products
$p_{j_1}\cdots p_{j_m}$, where $m\geq1$, $j_s\geq3$, and
$j_1+\cdots+j_m=\ell$.
By H\"older's inequality and \eqref{eq:cube-powersums},
\[
 \|p_{j_1}\cdots p_{j_m}\|_q
 \leq\prod_{s=1}^m\|p_{j_s}\|_{mq}
 \leq C_{\ell,q}\|u\|_\infty^{2m}
 \leq C_{\ell,q}\|u\|_\infty^2.
\]
Consequently, for fixed $k$,
\[
 \|b_\ell\|_q\leq C_{k,q}\|u\|_\infty^2,
 \quad 3\leq\ell\leq k.
\]
On the other hand, Khintchine's inequality and $\|u\|_2=1$
give uniform bounds for all fixed finite moments of $S_u$.
Since $\mathrm{He}_j$ is a polynomial of degree $j$, it follows
that $\|\mathrm{He}_j(S_u)\|_q\leq C_{j,q}$.

Comparing the coefficients of $t^k$ in the generating identity
now yields
\[
 V_{k,u}-\frac{\mathrm{He}_k(S_u)}{k!}
 =\sum_{\ell=3}^k
   \frac{\mathrm{He}_{k-\ell}(S_u)}{(k-\ell)!}\,b_\ell,
\]
with the sum understood to be zero for $k\leq2$.
Using H\"older's inequality with exponents $4,4$ on each
summand, we obtain
\begin{align*}
 \biggl\|V_{k,u}-\frac{\mathrm{He}_k(S_u)}{k!}\biggr\|_2
 &\leq\sum_{\ell=3}^k\frac{1}{(k-\ell)!}
   \|\mathrm{He}_{k-\ell}(S_u)\|_4\|b_\ell\|_4\leq C_k\|u\|_\infty^2.
\end{align*}
This proves the lemma, with a constant
independent of $n$ and $u$.

\end{proof}

We now use the Hermite expansion of $\psi_d$ to approximate the entire
vector of Walsh coefficients on the relevant levels. Truncating
this expansion before applying the preceding lemma gives an
$\ell_2$ estimate independent of the number of coefficients.

\begin{proposition}
\label{prop:cube-moment-vector}
Let
\[
 \mathcal I_d=\{k\in\{0,\ldots,d\}:k\equiv d\pmod2\},
\]
and for $\|u\|_2=1$ define
\begin{equation*}
 \rho_d(u)^2=
 \sum_{k\in\mathcal I_d}\sum_{|A|=k}
 \left|\mathbb E_\varepsilon
  [\psi_d(S_u)\varepsilon_A]-m_ku_A\right|^2.
\end{equation*}
There exists a  nondecreasing function
$\omega_d:[0,1]\to[0,\infty)$ with
$\omega_d(\delta)\to0$ as $\delta\downarrow0$, such that
\begin{equation*}
 \rho_d(u)\leq\omega_d(\|u\|_\infty)
\end{equation*}
for all dimensions and all unit vectors $u$.
\end{proposition}

\begin{proof}
For $L\geq d$, put
\[
 \psi_{d,L}(t)=\sum_{k=0}^L\frac{m_k}{k!}\mathrm{He}_k(t),
 \quad F_{L,u}=\sum_{k=0}^L m_kV_{k,u}.
\]
The Rademacher--Hermite approximation in
Lemma~\ref{lem:cube-rademacher-hermite} gives
\[
 \|F_{L,u}-\psi_{d,L}(S_u)\|_2\leq C_{d,L}\|u\|_\infty^2.
\]
On the other hand, the function $t\mapsto|\psi_d(t)-\psi_{d,L}(t)|^2$
has polynomial growth and is continuous outside the finitely
many zeros of $\mathrm{He}_d$. Applying
Lemma~\ref{lem:uniform-gaussian-expectation} and Hermite Parseval,
we obtain
\[
 \|\psi_d(S_u)-\psi_{d,L}(S_u)\|_2^2
 =\sum_{k>L}\frac{m_k^2}{k!}+o_{d,L}(1)
 \quad(\|u\|_\infty\to0),
\]
uniformly in the dimension for each fixed $L$.

Let $\Pi_{\mathcal I_d}$ be the orthogonal projection onto the
Walsh levels $k\in\mathcal I_d$. Since $L\geq d$,
\[
 \Pi_{\mathcal I_d}F_{L,u}
 =\sum_{k\in\mathcal I_d}m_kV_{k,u}.
\]
Walsh Parseval, contractivity of $\Pi_{\mathcal I_d}$, and the
triangle inequality yield
\begin{align*}
 \rho_d(u)
 &=\|\Pi_{\mathcal I_d}(\psi_d(S_u)-F_{L,u})\|_2\\
 &\leq\|\psi_d(S_u)-\psi_{d,L}(S_u)\|_2
       +\|\psi_{d,L}(S_u)-F_{L,u}\|_2.
\end{align*}
Consequently, for each fixed $L\geq d$,
\[
 \limsup_{\delta\downarrow0}
 \sup_{\substack{n\geq1,\ u\in\mathbb R^n,\ \|u\|_2=1\\
                    \|u\|_\infty\leq\delta}}\rho_d(u)
 \leq\Big(\sum_{k>L}\frac{m_k^2}{k!}\Big)^{1/2}.
\]
Letting $L\to\infty$ proves the uniform convergence to zero.

Finally, $\|\Pi_{\mathcal I_d}\psi_d(S_u)\|_2\leq1$, while
\[
 \Big\|\sum_{k\in\mathcal I_d}m_kV_{k,u}\Big\|_2^2
 =\sum_{k\in\mathcal I_d}m_k^2e_k(u^2)
 \leq\sum_{k\in\mathcal I_d}\frac{m_k^2}{k!}\leq1.
\]
Hence $\rho_d(u)\leq2$. Defining
\[
 \omega_d(\delta)=
 \sup_{\substack{n\geq1,\ u\in\mathbb R^n,\ \|u\|_2=1\\
                  \|u\|_\infty\leq\delta}}\rho_d(u)
 \quad(0<\delta\leq1),\quad \omega_d(0)=0,
\]
we obtain the asserted modulus.
\end{proof}

\subsection{The certifying operator and its trace}
\label{subsec:cube-operator}

We now use the preceding Walsh--Hermite estimates to construct
an endomorphism of the full homogeneous space to which
Lemma~\ref{lem:trace-domination} can be applied. Our aim is to
obtain a trace of order $n^d/d!$ together with an
$L^1$-domination constant asymptotic to $n^{d/2}/m_d$.
The resulting quotient will give the sharp lower bound for
the projection constant.

The construction must take into account all Walsh levels
arising from the restriction of a homogeneous polynomial to
the vertices. The full-vector estimate
of Proposition~\ref{prop:cube-moment-vector} allows us to
retain these levels simultaneously, with weights determined
by the Hermite expansion of $\psi_d$.

For $f\in X_{d,n}$, write the restriction of $f$ to the vertices as
\[
 f(\varepsilon)=\sum_{k\in\mathcal I_d}h_k(f)(\varepsilon),
 \quad
 h_k(f)(\varepsilon)=\sum_{|A|=k}
 \widehat f(A)\varepsilon_A,
 \quad
 \widehat f(A)=\mathbb E_\varepsilon
                  [f(\varepsilon)\varepsilon_A].
\]
We use the same symbol
$h_k(f)(x)=\sum_{|A|=k}\widehat f(A)x_A$
for its multilinear extension to $\mathbb R^n$.

To lift these components back to the homogeneous space of
degree $d$, put $q_2(x)=\sum_{j=1}^nx_j^2$ and define
\begin{equation}\label{eq:cube-U-def}
 U_nf(x)=\sum_{k\in\mathcal I_d}
 \frac{m_k}{m_d}q_2(x)^{(d-k)/2}h_k(f)(x).
\end{equation}
This is a well-defined endomorphism of the full homogeneous
space: since $d-k$ is even, each summand is a polynomial
of total degree $d$. The choice of $q_2$ is particularly
convenient for the subsequent estimates, as it gives every
Walsh component the same radial factor $\|x\|_2^d$.
The weights $m_k$ come from the Hermite coefficients of
the sign function, and the normalization by $m_d$ ensures
that $U_n$ acts as the identity on the tetrahedral space.
Thus the leading Walsh level already provides the main
contribution to the trace.

\begin{lemma}
\label{lem:cube-certificate-trace}
For fixed $d$,
\begin{equation}\label{eq:cube-trace}
 \operatorname{tr}U_n=
 \sum_{k\in\mathcal I_d}\binom nk
 \frac{m_k}{m_d}n^{(d-k)/2}
 =\binom nd+O_d(n^{d-1}).
\end{equation}
\end{lemma}

\begin{proof}
Every monomial of total degree $d$ can be written uniquely as
$x_Ax^{2\beta}$, where $A$ is its odd support and
$|A|=k\in\mathcal I_d$, $|\beta|=(d-k)/2$.
Its vertex restriction is $\varepsilon_A$, so that its only
nonzero Walsh component is $h_k(x_Ax^{2\beta})=x_A$.
Consequently,
\[
 U_n(x_Ax^{2\beta})
 =\frac{m_k}{m_d}x_Aq_2(x)^{(d-k)/2}.
\]
In particular, $U_n$ preserves the subspace spanned by the
monomials with a given odd support $A$, and maps all these
monomials to the same polynomial.

Put $j=(d-k)/2$. In the multinomial expansion
\[
 q_2(x)^j
 =\sum_{|\nu|=j}\frac{j!}{\nu!}x^{2\nu},
\]
the coefficient of $x_Ax^{2\beta}$ in its image under $U_n$
is $(m_k/m_d)j!/\beta!$. This is the corresponding diagonal
entry of $U_n$ in the monomial basis. For a fixed odd support
$A$, summing these diagonal entries over all $\beta$ of order
$j$ gives
\[
 \frac{m_k}{m_d}\sum_{|\beta|=j}\frac{j!}{\beta!}
 =\frac{m_k}{m_d}n^j,
\]
by the multinomial theorem. There are $\binom nk$ choices of
$A$, which proves the first identity in \eqref{eq:cube-trace}.

The term $k=d$ equals $\binom nd$, reflecting the fact that
$U_n$ fixes every tetrahedral monomial.
Every other permissible $k$ satisfies $k\leq d-2$; its
contribution to the trace is of order at most
\[
 n^{k+(d-k)/2}=n^{(d+k)/2}=O_d(n^{d-1}).
\]
Since there are only finitely many such levels for fixed $d$,
the second identity follows.
\end{proof}

It remains to establish the sharp domination estimate for
$U_n$. The main point is that the Walsh polynomial with
coefficients $m_ku_A$ can be paired with any polynomial in
the relevant Walsh levels almost as efficiently as the
bounded sign function $\psi_d(S_u)$, provided that $u$ is
sufficiently flat. We then use the geometry of the cube to
handle all evaluation points uniformly.

\begin{proposition}
\label{prop:cube-sharp-lower}
For each fixed $d\geq1$ there is a sequence $\epsilon_{d,n}\to0$
such that
\begin{equation*}
 \|U_nf\|_{C(K_n)}
 \leq\frac{n^{d/2}}{m_d}(1+\epsilon_{d,n})
       \mathbb E_\varepsilon|f(\varepsilon)|,
 \quad f\in X_{d,n}.
\end{equation*}
Consequently,
\begin{equation}\label{eq:cube-lower-final}
 \lambda(X_{d,n})\geq\frac{m_d}{d!}n^{d/2}(1-o_d(1)).
\end{equation}
\end{proposition}

\begin{proof}
For a unit vector $u$, consider the finite Walsh polynomial
\[
 H_u(\varepsilon)=\sum_{k\in\mathcal I_d}m_kV_{k,u}(\varepsilon).
\]
Walsh orthogonality and the elementary symmetric inequality,
together with \eqref{eq:cube-hermite-moments}, give
\begin{equation*}
 \|H_u\|_2^2
 =\sum_{k\in\mathcal I_d}m_k^2e_k(u_1^2,\ldots,u_n^2)
 \leq\sum_{k\in\mathcal I_d}\frac{m_k^2}{k!}\leq1.
\end{equation*}
On the other hand, the full-vector estimate of Proposition~\ref{prop:cube-moment-vector} is precisely
\begin{equation*}
 \|H_u-\Pi_{\mathcal I_d}\psi_d(S_u)\|_2
 \leq\omega_d(\|u\|_\infty).
\end{equation*}
Let $h$ be any Walsh polynomial supported on the levels
in $\mathcal I_d$. Since $\Pi_{\mathcal I_d}h=h$ and
$\Pi_{\mathcal I_d}$ is an orthogonal projection, we have
\[
 \mathbb E_\varepsilon[h\Pi_{\mathcal I_d}\psi_d(S_u)]
 =\mathbb E_\varepsilon[h\psi_d(S_u)].
\]
Thus we can use the pointwise bound $|\psi_d|\leq1$ without
requiring a corresponding pointwise bound for $H_u$.
By the Cauchy--Schwarz inequality and the estimate for $\|H_u-\Pi_{\mathcal I_d}\psi_d(S_u)\|_2$ above, followed by
Lemma~\ref{lem:cube-L1-L2}, we obtain
\begin{align}
 |\mathbb E_\varepsilon[hH_u]|
 &\leq|\mathbb E_\varepsilon[h\psi_d(S_u)]|
     +\|h\|_2
      \|H_u-\Pi_{\mathcal I_d}\psi_d(S_u)\|_2
 \nonumber\\
 &\leq \mathbb E_\varepsilon|h|
      +\|h\|_2\,\omega_d(\|u\|_\infty)
 \nonumber\\
 &\leq(1+3^d\omega_d(\|u\|_\infty))
          \mathbb E_\varepsilon|h|.
 \label{eq:cube-direct-pairing}
\end{align}
Without any flatness assumption, the bound $\|H_u\|_2\leq1$ obtained above gives the alternative bound
\begin{equation}\label{eq:cube-direct-coarse}
 |\mathbb E_\varepsilon[hH_u]|
 \leq\|h\|_2\|H_u\|_2
 \leq3^d\mathbb E_\varepsilon|h|.
\end{equation}
The first estimate is asymptotically sharp for flat vectors,
whereas the second is uniform over all unit vectors.
We now relate these pairings to the operator $U_n$.
Fix $x\in[-1,1]^n$. If $x=0$ then $U_nf(x)=0$.
Otherwise write $\sigma=\|x\|_2$ and $u=x/\sigma$.
By the homogeneity of $h_k(f)$,
\[
 q_2(x)^{(d-k)/2}h_k(f)(x)
 =\sigma^{d-k}\sigma^kh_k(f)(u)
 =\sigma^dh_k(f)(u).
\]
Moreover, by the definition of the Walsh coefficients,
\[
 h_k(f)(u)
 =\sum_{|A|=k}\widehat f(A)u_A
 =\mathbb E_\varepsilon[f(\varepsilon)V_{k,u}(\varepsilon)].
\]
Substituting these identities into \eqref{eq:cube-U-def}
gives
\begin{align*}
 (U_nf)(x)
 &=\frac{\sigma^d}{m_d}
   \sum_{k\in\mathcal I_d}m_kh_k(f)(u)=\frac{\sigma^d}{m_d}
   \sum_{k\in\mathcal I_d}m_k
     \mathbb E_\varepsilon[f(\varepsilon)V_{k,u}(\varepsilon)].
\end{align*}
Hence we have the exact algebraic identity
\begin{equation}\label{eq:cube-direct-identity}
 (U_nf)(x)=\frac{\sigma^d}{m_d}
     \mathbb E_\varepsilon[f(\varepsilon)H_u(\varepsilon)].
\end{equation}
Notice that it is the \emph{polynomial} $H_u$ whose Walsh
moments are exact; no correction of the bounded sign function
is needed. Its approximation by $\Pi_{\mathcal I_d}\psi_d(S_u)$
is used only to estimate the pairing.
The geometric point is that, on the cube,
\[
 \sigma\leq\sqrt n,
 \quad
 \|u\|_\infty=\frac{\|x\|_\infty}{\sigma}
 \leq\frac1{\sigma}.
\]
Thus directions corresponding to large Euclidean radii are
automatically flat. For points of smaller Euclidean radius,
the factor $\sigma^d$ in \eqref{eq:cube-direct-identity}
makes the coarse estimate sufficient.
More precisely, if $\sigma\leq n^{1/4}$, then
\eqref{eq:cube-direct-coarse}, applied to
$h=f|_{\{-1,1\}^n}$, yields
\[
 |(U_nf)(x)|
 \leq\frac{3^d\sigma^d}{m_d}
       \mathbb E_\varepsilon|f(\varepsilon)|
 \leq\frac{n^{d/2}}{m_d}\,3^dn^{-d/4}
       \mathbb E_\varepsilon|f(\varepsilon)|.
\]
This contribution is negligible on the scale $n^{d/2}$.
If $\sigma>n^{1/4}$, then
$\|u\|_\infty\leq n^{-1/4}$, and we can use the sharp
pairing estimate \eqref{eq:cube-direct-pairing}.
Since $\omega_d$ is nondecreasing, we obtain
\[
 |(U_nf)(x)|
 \leq\frac{n^{d/2}}{m_d}
       \left(1+3^d\omega_d(n^{-1/4})\right)
       \mathbb E_\varepsilon|f(\varepsilon)|.
\]
Combining the two cases, we have for every $x\in[-1,1]^n$
\[
 |(U_nf)(x)|
 \leq\frac{n^{d/2}}{m_d}
 \left(1+3^d\omega_d(n^{-1/4})+3^dn^{-d/4}\right)
 \mathbb E_\varepsilon|f(\varepsilon)|.
\]
The factor in parentheses tends to one for fixed $d$.
Taking the supremum over the entire cube proves the proposition, with
\[
 \epsilon_{d,n}
 =3^d\omega_d(n^{-1/4})+3^dn^{-d/4}.
\]
Finally, applying Lemma~\ref{lem:trace-domination} with the
uniform probability measure on the vertices gives
\[
 |\operatorname{tr}U_n|
 \leq\frac{n^{d/2}}{m_d}(1+\epsilon_{d,n})
       \lambda(X_{d,n}).
\]
By the trace formula \eqref{eq:cube-trace},
\[
 \operatorname{tr}U_n
 =\binom nd+O_d(n^{d-1})
 =\frac{n^d}{d!}(1+O_d(n^{-1})).
\]
In particular, the trace is positive for all sufficiently large
$n$. Therefore
\begin{align*}
 \lambda(X_{d,n})
 \geq\frac{m_d|\operatorname{tr}U_n|}
             {n^{d/2}(1+\epsilon_{d,n})}=\frac{m_d}{d!}n^{d/2}
       \frac{1+O_d(n^{-1})}{1+\epsilon_{d,n}}
 \geq\frac{m_d}{d!}n^{d/2}(1-o_d(1)).
\end{align*}
This proves \eqref{eq:cube-lower-final}.
\end{proof}

\subsection{The sharp asymptotics on the real cube}
\label{subsec:real-cube-asymptotics}

We now return to the main objective of this section: the
determination of the sharp leading asymptotics of the projection
constants on the real cube. For the tetrahedral space, the
Hermite asymptotic is already known from the Walsh projection
formula. The preceding arguments show that the passage to the
full homogeneous space leaves this leading term unchanged.
Indeed, the controlled complementary projection provides the
required upper bound, while the Hermite-sign trace certificate
gives the matching lower bound. Combining these two estimates,
we obtain the following result.

\begin{theorem}
\label{thm:real-cube-complete}
For every fixed $d\geq1$,
\begin{equation*}
 \lim_{n\to\infty}
 \frac{\lambda(\mathcal P_d(\ell_\infty^n(\mathbb R)))}
 {\sqrt{\dim\mathcal P_d(\ell_\infty^n(\mathbb R))}}
 =\frac{\mathbb E|\mathrm{He}_d(G)|}{\sqrt{d!}}.
\end{equation*}
The same limit holds for the tetrahedral subspaces.
Moreover,
\begin{equation*}
 \lambda(\mathcal P_d(\ell_\infty^n(\mathbb R)))
 =\lambda(\mathcal T_d(\ell_\infty^n(\mathbb R)))
      +o_d(n^{d/2}).
\end{equation*}
\end{theorem}

\begin{proof}
Restriction to the vertices identifies the tetrahedral space
isometrically with the homogeneous Walsh layer of degree $d$.
Its canonical Walsh projection is minimal by Rudin averaging
and uniqueness on the vertex group. The known asymptotic from
\cite[Theorem~4.1]{BooleanCube} also follows directly from
Lemma~\ref{lem:cube-rademacher-hermite} and
Lemma~\ref{lem:uniform-gaussian-expectation}: at
$u=n^{-1/2}(1,\ldots,1)$,
\[
 \lambda(\mathcal T_d(\ell_\infty^n(\mathbb R)))
 =n^{d/2}\mathbb E_\varepsilon|V_{d,u}|
 =\frac{\mathbb E|\mathrm{He}_d(G)|}{d!}n^{d/2}
   +o_d(n^{d/2}).
\]
For $d=1$ the two spaces coincide, so the assertion follows
directly from this formula. We therefore assume $d\geq2$.
At $r=\infty$, the projection $Q_{\infty,n}$ defined in
\eqref{eq:walsh-projection} realizes the canonical Walsh
projection on the cube. In particular,
\[
 \|Q_{\infty,n}\|
 =\lambda(\mathcal T_d(\ell_\infty^n(\mathbb R))).
\]
Proposition~\ref{prop:real-complement} therefore gives
\begin{align*}
 \lambda(\mathcal P_d(\ell_\infty^n(\mathbb R)))
 &\leq\lambda(\mathcal T_d(\ell_\infty^n(\mathbb R)))
       +O_d(n^{(d-1)/2})=\frac{\mathbb E|\mathrm{He}_d(G)|}{d!}n^{d/2}
       +o_d(n^{d/2}),
\end{align*}
since $n^{(d-1)/2}=o(n^{d/2})$.
On the other hand, the Hermite-sign trace certificate,
through \eqref{eq:cube-lower-final}, gives
\[
 \lambda(\mathcal P_d(\ell_\infty^n(\mathbb R)))
 \geq\frac{\mathbb E|\mathrm{He}_d(G)|}{d!}n^{d/2}
       (1-o_d(1)).
\]
The upper and lower bounds thus yield
\[
 \lambda(\mathcal P_d(\ell_\infty^n(\mathbb R)))
 =\frac{\mathbb E|\mathrm{He}_d(G)|}{d!}n^{d/2}
       +o_d(n^{d/2}).
\]
Since, for fixed $d$,
\[
 \dim\mathcal P_d(\ell_\infty^n(\mathbb R))
 \sim\dim\mathcal T_d(\ell_\infty^n(\mathbb R))
 \sim\frac{n^d}{d!},
\]
we obtain the limit in the theorem for both spaces.
Finally, subtracting their leading asymptotic formulas gives the last assertion of the theorem.
\end{proof}

\section{Euclidean spheres: classical benchmarks and tetrahedral projections}
\label{sec:euclidean}

The full homogeneous spaces on Euclidean spheres admit classical
invariant-kernel formulas under the orthogonal or unitary group.
The tetrahedral subspaces retain only coordinate signs or phases
and permutations, a nontransitive symmetry group. We use the
ambient spherical formulas for lower bounds and construct separate
projections for the upper bounds.

Throughout this section $d$ is fixed and $n$ tends to infinity.
Write $S_{\mathbb K}^{n-1}$ for the unit sphere of
$\ell_2^n(\mathbb K)$, endowed with its normalized rotation-invariant
probability measure $\sigma_{\mathbb K,n}$, and abbreviate
\[
 D_{d,n}=\binom nd,
 \quad \mathcal T_{d,n}^{\mathbb K}
 =\mathcal T_d(\ell_2^n(\mathbb K)).
\]
The case $d=1$ is classical and will be recorded after the
higher-degree argument.

\subsection{The full homogeneous spaces: results used from the literature}
\label{subsec:euclidean-classical}

We recall the established projection formulas needed below,
without reproducing their proofs.

For complex scalars the Ryll--Wojtaszczyk formula \cite{RW}, also
recalled in \cite[Equation~(4)]{ComplexSphere}, is
\begin{equation}\label{eq:euclidean-complex-full}
 \lambda\bigl(\mathcal P_d(\ell_2^n(\mathbb C))\bigr)
 =\frac{\Gamma(n+d)\Gamma(1+d/2)}
 {\Gamma(d+1)\Gamma(n+d/2)}.
\end{equation}
Since $\dim\mathcal P_d(\ell_2^n(\mathbb C))
 =\binom{n+d-1}{d}\sim n^d/d!$, the Gamma quotient immediately
gives
\[
 \lim_{n\to\infty}
 \frac{\lambda(\mathcal P_d(\ell_2^n(\mathbb C)))}
 {\sqrt{\dim\mathcal P_d(\ell_2^n(\mathbb C))}}
 =\frac{\Gamma(1+d/2)}{\sqrt{d!}}.
\]
For real scalars, the minimality of the canonical invariant
projections and the relevant Jacobi--Gegenbauer integral formulas
are established in \cite[Theorem~3.1 and Section~5]{RealSphere}.
That paper first treats complex-valued polynomials on the real
sphere and passes to real-valued functions in its Section~5. The fixed-degree,
high-dimensional asymptotic was established in
\cite[Theorem~2.12]{Representation}. We shall recover its
real-scalar conclusion below from our tetrahedral estimates,
without using that asymptotic as an input.
For the later tetrahedral lower bound, recall the harmonic
decomposition on $S_{\mathbb R}^{n-1}$:
\[
 \mathcal P_d=\mathcal H_d\oplus\mathcal H_{d-2}
 \oplus\cdots,
\]
where $\mathcal H_k$ denotes the real spherical harmonics of degree
$k$. The full invariant orthogonal projection is minimal, and its
kernel is the sum of the harmonic kernels. The lower-degree harmonic projections are minimal as well;
by the Kadets--Snobar theorem and the dimension formula their
norms are $O_d(n^{(d-2)/2})$ for $d\geq2$. Thus the full
projection and its degree-$d$ harmonic component have the
same leading norm. We use this observation below.

\subsection{A complex lower bound from the ambient holomorphic space}
\label{subsec:euclidean-complex-lower}

The ambient space is the full holomorphic homogeneous space on
the complex sphere, realized as the harmonic block
$\mathcal H_{d,0}(S_{\mathbb C}^{n-1})$
(the bihomogeneous harmonic polynomials of bidegree $(d,0)$).
For $n\geq2$, the unitary action on this block has scalar
commutant. Indeed, any commuting endomorphism is diagonal in the
monomial basis by the coordinate phase action; in particular it
acts by a scalar on $z_1^d$. The unitary translates of $z_1^d$
span the full homogeneous space, since the $d$th powers of linear
forms span that space by polarization. Hence the endomorphism
acts by the same scalar everywhere. This is also a consequence
of the classical irreducibility of the holomorphic block.
 The tetrahedral space
embeds isometrically in the block, so Proposition~\ref{prop:reverse}
applies with $\Delta=1$.

\begin{proposition}
\label{prop:complex-sphere-lower}
For every $n\geq d\geq1$,
\[
 \lambda(\mathcal T_{d,n}^{\mathbb C})
 \geq D_{d,n}\frac{\Gamma(n)\Gamma(1+d/2)}
 {\Gamma(n+d/2)}.
\]
In particular,
\begin{equation}\label{eq:euclidean-complex-tetra-lower}
 \liminf_{n\to\infty}
 \frac{\lambda(\mathcal T_{d,n}^{\mathbb C})}
 {\sqrt{D_{d,n}}}\geq c_{\mathbb C,d}.
\end{equation}
\end{proposition}

\begin{proof}
For $n=d=1$ the assertion of the finite-dimensional bound is
immediate. For $n\geq2$, Proposition~\ref{prop:reverse} and the
Ryll--Wojtaszczyk formula \eqref{eq:euclidean-complex-full} give
\begin{align*}
 \lambda(\mathcal T_{d,n}^{\mathbb C})
 &\geq\frac{D_{d,n}}{\binom{n+d-1}{d}}
       \lambda(\mathcal P_d(\ell_2^n(\mathbb C)))\\
 &=D_{d,n}\frac{\Gamma(n)\Gamma(1+d/2)}{\Gamma(n+d/2)}.
\end{align*}
The fixed-degree Gamma ratio asymptotic and $D_{d,n}\sim n^d/d!$
give \eqref{eq:euclidean-complex-tetra-lower}.
\end{proof}

\subsection{A real lower bound from the ambient harmonic space}
\label{subsec:euclidean-real-lower}

Every squarefree real monomial is harmonic: its second partial
derivative in each coordinate is zero. Thus
\[
 \mathcal T_{d,n}^{\mathbb R}
 \subset\mathcal H_d(S_{\mathbb R}^{n-1}).
\]
For $n\geq2$, the action of $O(n)$ on $\mathcal H_d$ has scalar
commutant. The stabilizer of a point fixes a one-dimensional
subspace spanned by the zonal harmonic
\cite{RealSphere}. Any commuting endomorphism
acts by a scalar on this line and by the same scalar on its
translates. Those translates span $\mathcal H_d$, since the
zonal reproducing kernels at all points separate its elements.
The inclusion above is isometric, so
Proposition~\ref{prop:reverse} again applies with $\Delta=1$.

Put
\[
 M_{d,n}=\dim\mathcal H_d(S_{\mathbb R}^{n-1})
 =\binom{n+d-1}{d}-\binom{n+d-3}{d-2},
\]
where the second term is read as zero when $d=1$.
Let $P_{d,n}$ be the zonal polynomial of degree $d$, normalized
by $P_{d,n}(1)=1$; for $n\geq3$,
\[
 P_{d,n}(t)=\frac{C_d^{(n-2)/2}(t)}{C_d^{(n-2)/2}(1)}.
\]
The classical harmonic addition formula and the minimality of
the invariant projection \cite{RealSphere} give
\begin{equation}\label{eq:euclidean-harmonic-integral}
 \lambda(\mathcal H_d)=M_{d,n}
 \int_{S_{\mathbb R}^{n-1}}|P_{d,n}(y_1)|\,d\sigma_{\mathbb R,n}(y).
\end{equation}
By Proposition~\ref{prop:reverse}, the dimension factor $M_{d,n}$
cancels and we obtain
\begin{equation}\label{eq:euclidean-real-reverse}
 \lambda(\mathcal T_{d,n}^{\mathbb R})
 \geq D_{d,n}\int_{S_{\mathbb R}^{n-1}}|P_{d,n}(y_1)|
    \,d\sigma_{\mathbb R,n}(y).
\end{equation}
A conditional Gaussian moment now gives an explicit
finite-dimensional lower bound, complementing the complex
estimate obtained from the full holomorphic space.

\begin{proposition}
\label{prop:real-spherical-benchmark}
For every $n\geq d\geq1$,
\begin{equation}\label{eq:euclidean-real-finite-lower}
 \lambda(\mathcal T_{d,n}^{\mathbb R})
 \geq D_{d,n}
 \frac{\Gamma(n/2)}{2^{d/2}\Gamma((n+d)/2)}
 \mathbb E|\mathrm{He}_d(G)|.
\end{equation}
In particular, for fixed $d$,
\begin{equation}\label{eq:euclidean-real-tetra-lower}
 \liminf_{n\to\infty}
 \frac{\lambda(\mathcal T_{d,n}^{\mathbb R})}
 {\sqrt{D_{d,n}}}\geq c_{\mathbb R,d}.
\end{equation}
The corresponding limit of the zonal integral will be recovered
after Theorem~\ref{thm:euclidean-tetra}.
\end{proposition}

\begin{proof}
The case $n=d=1$ of \eqref{eq:euclidean-real-finite-lower}
is immediate. For $n\geq2$, let $h_{d,n}$ be the solid zonal
harmonic, whose restriction to the sphere is $P_{d,n}(y_1)$
and which satisfies $h_{d,n}(te_1)=t^d$.
Write $g=(G,G')$ for a standard Gaussian vector in
$\mathbb R\oplus\mathbb R^{n-1}$. The Gaussian heat-operator
identity in the last $n-1$ variables, together with
$\Delta' h_{d,n}=-\partial_1^2 h_{d,n}$, gives
\begin{align*}
 \mathbb E[h_{d,n}(G,G')\mid G]
 &=\sum_{j=0}^{\lfloor d/2\rfloor}
 \frac{1}{2^j j!}(\Delta')^j h_{d,n}(G,0)\\
 &=\sum_{j=0}^{\lfloor d/2\rfloor}
 \frac{(-1)^j d!}{2^j j!(d-2j)!}G^{d-2j}
 =\mathrm{He}_d(G).
\end{align*}
Conditional Jensen and the independence of the Gaussian radius
and direction yield
\[
 \mathbb E|\mathrm{He}_d(G)|
 \leq\mathbb E|h_{d,n}(g)|
 =\mathbb E\|g\|_2^d
 \int_{S_{\mathbb R}^{n-1}}|P_{d,n}(y_1)|\,d\sigma_{\mathbb R,n}(y).
\]
Since $\mathbb E\|g\|_2^d=2^{d/2}\Gamma((n+d)/2)/\Gamma(n/2)$,
inserting this estimate into \eqref{eq:euclidean-real-reverse}
proves \eqref{eq:euclidean-real-finite-lower}. The Gamma ratio
asymptotic and $D_{d,n}\sim n^d/d!$ give
\eqref{eq:euclidean-real-tetra-lower}.

\end{proof}

\subsection{A logarithmic-scale thinning estimate}
\label{subsec:euclidean-scale}

The lower bounds above need no new projection. For the upper
bound, the unthinned Gaussian pair in the construction of random pairs below (with $q=1$) gives precisely
the orthogonal projection: by Gaussian radial independence the
averaged kernel is proportional to the tetrahedral reproducing
kernel, and trace normalization fixes the proportionality factor.
As will be shown in Section~\ref{subsec:quadratic-contrast},
this projection is not asymptotically minimal in the complex case
for any $d\geq2$. This gives a concrete reason to modify the
unthinned construction.
We therefore seek a family of random polynomials which is
simultaneously well normalized and uniformly controlled at
\emph{all} points of the sphere. The obstacle is that the squared coordinate
moduli of an evaluation point may be highly concentrated.
Rather than trying to make every coefficient profile flat,
we shall control the flatness error weighted by the size of
the associated tetrahedral chaos. The following estimate shows
that this weighted error becomes small when averaged over
logarithmic scales of Bernoulli thinnings.

\smallskip

For a nonnegative vector $s=(s_1,\ldots,s_n)$ put
\[
 \kappa(s)=\frac{\sum_i s_i^2}{(\sum_i s_i)^2}
 \quad\text{when }s\ne0,
 \quad\kappa(0)=0.
\]
This is the fourth-moment flatness parameter after replacing
$s_i$ by $|a_i|^2$. In particular, $\kappa(s)$ measures
the concentration of the normalized weights, whereas
$e_d(s)^{1/2}$ is the $L^2$-norm of the corresponding
tetrahedral chaos. It is their product
$e_d(s)^{1/2}\kappa(s)^{1/2}$ that will occur in the
subsequent approximation estimates.

A single thinning scale need not make the normalized weighted
error small uniformly over all profiles. Indeed, if $q\to0$
with $nq\to\infty$, take $t$ uniform on $m=\lceil1/q\rceil$
coordinates (for sufficiently large $n$). On the event that
exactly $d$ of these coordinates survive, the integrand before
averaging equals $(qm)^{-d/2}/\sqrt d$, and this event has
probability tending to $e^{-1}/d!$. If $q$ stays bounded away
from zero, take $m=d$ and use the event that all $d$ survive;
its contribution to the expected normalized error is
$q^{d/2}/d^{(d+1)/2}$. These examples explain the need to
average scales in our weighted-flatness estimate; they do not
exclude other constructions using a single scale.

\begin{theorem}[Multiscale thinning]
\label{thm:scale-thinning}
Let $d\geq2$ and $t_i\geq0$, $\sum_{i=1}^n t_i=1$. For each
$q\in(0,1]$, let $\xi^{(q)}_1,\ldots,\xi^{(q)}_n$ be independent
Bernoulli variables of mean $q$. Then
\begin{equation}\label{eq:scale-thinning}
 \int_0^1 q^{-d/2}\,
 \mathbb E_q\left[
 e_d(\xi^{(q)}\!\cdot t)^{1/2}
 \kappa(\xi^{(q)}\!\cdot t)^{1/2}\right]
 \frac{dq}{q}
 \leq\frac{2}{\sqrt{(d-1)!}}
 \Big(\sum_{k=1}^n\frac1k\Big)^{1/2}.
\end{equation}
The product $\xi^{(q)}\!\cdot t$ is coordinatewise.
There is no requirement to couple the Bernoulli vectors at
different scales.
\end{theorem}

\begin{proof}
Relabel the coordinates so that
$t_1\geq t_2\geq\cdots\geq t_n$.
Fix $q\in(0,1)$ and put $s_i=\xi_i^{(q)}t_i$.
Samples with $s=0$ contribute nothing to the expectation.
On a nonzero sample let $k$ be the first selected index;
by our ordering, $t_k$ is the largest selected weight.
Let $s'$ consist of the selected weights with indices larger
than $k$, and put $S=\sum_i s_i$.

\smallskip

The key observation is that the largest selected weight
controls the flatness parameter, while the remaining weights
control a tetrahedral expression of degree $d-1$.
Indeed, since every nonzero $s_i\leq t_k$, we have
\begin{equation*}
 \kappa(s)=\frac{\sum_i s_i^2}{S^2}
 \leq\frac{t_k\sum_i s_i}{S^2}
 =\frac{t_k}{S}.
\end{equation*}
For any nonnegative vector $a$,
$d\,e_d(a)\leq e_1(a)e_{d-1}(a)$: in the expansion of the
right-hand side every product of $d$ distinct coordinates
appears $d$ times, along with other nonnegative terms.
Separating the terms in $e_d(s)$ according to whether they
contain the first selected coordinate, we obtain
\[
 e_d(s)=t_ke_{d-1}(s')+e_d(s')
 \leq\Big(t_k+\frac1d\sum_i s_i'\Big)e_{d-1}(s')
 \leq S\,e_{d-1}(s').
\]
Combining this with the bound $\kappa(s)\leq t_k/S$, the total
selected mass $S$ cancels, giving the pointwise bound
\begin{equation*}
 e_d(s)\kappa(s)\leq t_ke_{d-1}(s').
\end{equation*}
Thus the weighted flatness error is controlled by the largest
selected weight and an elementary symmetric polynomial of
one lower degree. The bound remains valid when fewer than
$d$ coordinates are selected, since then the left-hand side
vanishes.

\smallskip

We now condition on the first selected index. The event
that $k$ is the first selected index has probability
$q(1-q)^{k-1}$ and is independent of all later selections.
Consequently, the remaining coordinates are still independent
Bernoulli thinnings of the tail $(t_{k+1},\ldots,t_n)$.
Applying Jensen's inequality, we obtain
\begin{align*}
 \mathbb E_q[e_{d-1}(s')^{1/2}\mid k\text{ first}]
 &\leq\bigl(\mathbb E_q[e_{d-1}(s')\mid k\text{ first}]\bigr)^{1/2}\\
 &=q^{(d-1)/2}e_{d-1}(t_{k+1},\ldots,t_n)^{1/2}\leq\frac{q^{(d-1)/2}}{\sqrt{(d-1)!}}.
\end{align*}
Here the equality follows because every product of $d-1$
distinct tail coordinates survives with probability $q^{d-1}$,
and the last inequality uses
$(d-1)!e_{d-1}(a)\leq(\sum_i a_i)^{d-1}$.
Taking square roots in the pointwise bound above and summing
over the possible first selected indices, we obtain
\begin{equation*}
 \mathbb E_q\left[e_d(s)^{1/2}\kappa(s)^{1/2}\right]
 \leq\frac{q^{(d+1)/2}}{\sqrt{(d-1)!}}
 \sum_{k=1}^n\sqrt{t_k}(1-q)^{k-1}.
\end{equation*}
The factor $q^{(d+1)/2}$ combines the probability $q$ of
selecting the first coordinate with the factor $q^{(d-1)/2}$
coming from the remaining chaos. After the normalization
by $q^{-d/2}$, a factor $q^{1/2}$ remains. Hence integration
against $dq/q$ reduces the contribution of the $k$-th
coordinate to the beta integral
\[
 \int_0^1 q^{-1/2}(1-q)^{k-1}\,dq
 =B(1/2,k)\leq\frac{2}{\sqrt{k}}.
\]
Indeed, writing $B_k=B(1/2,k)$, the beta-function recurrence
gives $B_1=2$ and $B_{k+1}=kB_k/(k+1/2)$. Therefore
\[
 \frac{(k+1)B_{k+1}^2}{kB_k^2}
 =\frac{k(k+1)}{(k+1/2)^2}<1,
\]
so that $kB_k^2\leq B_1^2=4$ for every $k\geq1$.
Integrating the bound obtained above now gives
\[
 \int_0^1 q^{-d/2}
 \mathbb E_q\left[e_d(s)^{1/2}\kappa(s)^{1/2}\right]
 \frac{dq}{q}
 \leq\frac{2}{\sqrt{(d-1)!}}
       \sum_{k=1}^n\sqrt{\frac{t_k}{k}}.
\]
Finally, Cauchy--Schwarz and $\sum_k t_k=1$ yield
\[
\sum_{k=1}^n\sqrt{\frac{t_k}{k}} \leq\Big(\sum_{k=1}^n t_k\Big)^{1/2}
\Big(\sum_{k=1}^n\frac1k\Big)^{1/2} =\Big(\sum_{k=1}^n\frac1k\Big)^{1/2}.
\]
This proves \eqref{eq:scale-thinning}.
All terms are nonnegative, so Tonelli's theorem justifies
the interchanges of sums, expectations, and scale integrals.
\end{proof}

The bound in \eqref{eq:scale-thinning} is $O_d(\sqrt{\log n})$.
For $n\geq2$, normalizing $dq/q$ on $[n^{-1/2},1]$, whose
mass is $\tfrac12\log n$, therefore yields
\[
 \frac{2}{\log n}\int_{n^{-1/2}}^1
 q^{-d/2}\,
 \mathbb E_q\left[
 e_d(\xi^{(q)}\!\cdot t)^{1/2}
 \kappa(\xi^{(q)}\!\cdot t)^{1/2}\right]
 \frac{dq}{q}
 =O_d((\log n)^{-1/2}),
\]
uniformly over all nonnegative profiles $t$ with
$\sum_i t_i=1$.
The important point is that the same logarithmic distribution
of scales works for every profile. We do not claim that any
particular thinning produces a flat vector; rather, the
weighted flatness error becomes negligible after averaging.
This uniformity is precisely what is needed to control the
projection norm in the random-pair construction below.

\subsection{Random pairs and the Euclidean tetrahedral upper bound}
\label{subsec:euclidean-random-pairs}

We now construct the projections giving the sharp upper bound.
The random-pair principle reduces the problem to finding a
random tetrahedral polynomial $p$ and a coupled evaluation
point $z$ such that the diagonal pairing $\mathbb E[p(z)]$
is large, while $\mathbb E|p(w)|$ is uniformly small over
all points $w$ of the sphere. We shall use Gaussian
coefficients together with the logarithmic-scale thinnings
of the preceding subsection. The role of the thinning is
to control the off-diagonal values without losing the
leading term in the diagonal normalization.

\smallskip

The construction applies to both fields. The only field
dependence in the leading constant comes from the first
absolute moment of the corresponding Gaussian chaos.

\smallskip

First observe that the coordinate sign-permutation group over
$\mathbb R$, and the coordinate phase-permutation group over
$\mathbb C$, preserve the Euclidean sphere and the tetrahedral
space. In the monomial basis $\{x_A:|A|=d\}$, distinct monomials
carry distinct characters under the diagonal sign or phase
subgroup. Hence every operator commuting with this subgroup
is diagonal in the monomial basis. Since coordinate
permutations act transitively on the $d$-element subsets,
commutation with the permutations forces all diagonal
entries to coincide. Consequently every operator on
$\mathcal T_{d,n}^{\mathbb K}$ commuting with the full group
is a scalar multiple of the identity. The same argument applies
to tetrahedral polynomials on the unit ball of any symmetric
sequence norm.

\smallskip

This verifies the scalar-commutant hypothesis in
Theorem~\ref{thm:random-pair}. The distinction between that hypothesis
and uniqueness of an equivariant projection on the ambient function
space is discussed after the theorem.

\smallskip

The estimate for a flat Gaussian chaos is available from
Proposition~\ref{prop:gaussian-chaos}, but for the multiscale
argument we need a more precise form. In particular, the
approximation error must be measured relative to the actual
$L^2$-norm of the tetrahedral chaos, rather than merely in
terms of the Euclidean norm of its coefficient vector.

\smallskip

For $a\in\mathbb K^n$, we use the flatness statistic from
the preceding subsection in the form $\kappa(|a|^2)$, where
$|a|^2=(|a_1|^2,\ldots,|a_n|^2)$.
For independent standard $\mathbb K$-Gaussian variables $g_i$,
set
\[
 \mathcal G_{\mathbb K,d}(a)=
 \mathbb E_g\bigg|
 \sum_{|A|=d}\prod_{i\in A}a_i g_i\bigg|.
\]
The following estimate retains the actual variance of the
squarefree chaos and is therefore suited to the weighted
flatness estimate of Theorem~\ref{thm:scale-thinning}.

\begin{lemma}[Variance-sensitive Gaussian estimate]
\label{lem:gaussian-flat-sensitive}
For every fixed $d\geq2$ there is $C_{\mathbb K,d}<\infty$
such that
\begin{equation*}
 \mathcal G_{\mathbb K,d}(a)
 \leq c_{\mathbb K,d}
 \sqrt{e_d(|a_1|^2,\ldots,|a_n|^2)}
 \left(1+C_{\mathbb K,d}\sqrt{\kappa(|a|^2)}\right).
\end{equation*}
When fewer than $d$ coordinates of $a$ are nonzero, both sides
are understood to vanish.
\end{lemma}

\begin{proof}
The vanishing case is immediate. Otherwise write
$a=\|a\|_2u$ with $\|u\|_2=1$, and put
\[
 V=\sum_{|A|=d}u_Ag_A,
 \quad
 \sigma_d=\sqrt{e_d(|u_1|^2,\ldots,|u_n|^2)}>0.
\]
By orthogonality of the squarefree Gaussian monomials,
$\|V\|_2=\sigma_d$. Thus the normalized squarefree chaos
$W=V/\sigma_d$ has $L^2$-norm one.
To compare $W$ with the limiting one-dimensional chaos, put
\[
 \Phi=\frac{\mathcal W_d(S_u)}{\sqrt{d!}},
 \quad S_u=\sum_i u_ig_i.
\]
Since $S_u$ is a standard $\mathbb K$-Gaussian variable,
$\|\Phi\|_2=1$ and $\mathbb E|\Phi|=c_{\mathbb K,d}$.
The orthogonal Gaussian-chaos expansion used in the proof of
Proposition~\ref{prop:gaussian-chaos} gives
\[
 \Phi=\sqrt{d!}\,V+\mathcal R
     =\sqrt{d!}\,\sigma_d W+\mathcal R,
 \quad \mathcal R\perp W,
\]
where $\mathcal R$ is the remainder consisting of the terms with
repeated indices. In particular, the squarefree component
of $\Phi$ is a scalar multiple of $W$.
Since both $W$ and $\Phi$ have $L^2$-norm one, we obtain
\[
 \|W-\Phi\|_2^2
 =2-2\operatorname{Re}\langle W,\Phi\rangle
 =2\left(1-\sqrt{d!}\,\sigma_d\right).
\]
By Lemma~\ref{lem:collision},
\[
 0<d!\sigma_d^2\leq1,
 \quad
 1-d!\sigma_d^2
 \leq\binom d2\kappa(|u|^2).
\]
Consequently,
\[
 \|W-\Phi\|_2^2
 \leq2(1-d!\sigma_d^2)
 \leq2\binom d2\kappa(|u|^2).
\]
Using the triangle inequality and the $L^2$-bound on
the difference, we conclude that
\[
 \mathbb E|W|
 \leq\mathbb E|\Phi|+\|W-\Phi\|_2
 \leq c_{\mathbb K,d}
     +\sqrt{2\binom d2}\sqrt{\kappa(|u|^2)}.
\]
It remains to undo the normalization. By homogeneity,
\[
 \mathcal G_{\mathbb K,d}(a)
 =\|a\|_2^d\sigma_d\,\mathbb E|W|,
 \quad
 \|a\|_2^d\sigma_d=\sqrt{e_d(|a|^2)}.
\]
Since $\kappa(|a|^2)=\kappa(|u|^2)$, multiplication by
$\sigma_d\|a\|_2^d$ proves the lemma, with
\(
 C_{\mathbb K,d}
 =\frac{\sqrt{2\binom d2}}{c_{\mathbb K,d}}.
\)
\end{proof}

We are now in a position to construct a single distribution
of random pairs that works simultaneously for all evaluation
points on the sphere. The variance-sensitive estimate controls
the Gaussian part of the construction, while the multiscale
thinning estimate makes the remaining flatness error negligible.

\begin{theorem}
\label{thm:euclidean-tetra}
For each fixed $d\geq1$ and $\mathbb K\in\{\mathbb R,\mathbb C\}$,
\begin{equation*}
 \lim_{n\to\infty}
 \frac{\lambda(\mathcal T_d(\ell_2^n(\mathbb K)))}
 {\sqrt{\binom nd}}
 =c_{\mathbb K,d}.
\end{equation*}
For $d\geq2$ the projections constructed below satisfy the
quantitative upper estimate
\begin{equation*}
 \lambda(\mathcal T_d(\ell_2^n(\mathbb K)))
 \leq c_{\mathbb K,d}\sqrt{\binom nd}
 \bigl(1+O_{\mathbb K,d}((\log n)^{-1/2})\bigr).
\end{equation*}
\end{theorem}

\begin{proof}
The lower bounds are
\eqref{eq:euclidean-real-tetra-lower} and
\eqref{eq:euclidean-complex-tetra-lower}. It remains to construct
the projections giving the upper bound.
Fix $d\geq2$, $n\geq d$, and put
\begin{equation*}
 q_0=n^{-1/2},\quad
 \Lambda=\log(1/q_0)=\tfrac12\log n,
 \quad d\nu(q)=\frac{dq}{\Lambda q},
 \quad q_0\leq q\leq1.
\end{equation*}
This choice gives a logarithmic interval of length
$\Lambda\to\infty$, while ensuring that the expected number
$qn$ of retained coordinates is at least $\sqrt n$ at
every sampled scale. The former is needed for the uniform
off-diagonal estimate, and the latter for the diagonal
normalization.
We first sample $q$ from $\nu$, then independent Bernoulli-$q$
variables $\xi_1,\ldots,\xi_n$, and independently a vector
$g=(g_1,\ldots,g_n)$ of standard real or circular complex
Gaussian variables. Set
\[
 v=(\xi_i g_i)_{i=1}^n.
\]
We write $\mathbb E_q$ for expectation over the Bernoulli
and Gaussian variables at fixed $q$, and $\mathbb E_\xi$
and $\mathbb E_g$ for the corresponding partial expectations.
The polynomial in our random pair is, up to normalization,
the squarefree part of the $d$-th power of the linear form
$w\mapsto\langle w,v\rangle$. We couple it with the direction
of $v$ in order to obtain a large diagonal value. The factor
$q^{-d/2}$ compensates for the loss of size due to the
Bernoulli thinning.
More precisely, define
\begin{equation*}
 p_\omega(w)=q^{-d/2}
 \sum_{|A|=d}\prod_{i\in A}\overline{v_i}w_i,
 \quad
 z_\omega=\frac{v}{\|v\|_2}\quad(v\ne0).
\end{equation*}
When $v=0$, take $p_\omega=0$ and $z_\omega=e_1$.
In the real case conjugation does nothing.
Every $p_\omega$ is tetrahedral and $z_\omega$ lies on the
appropriate Euclidean sphere. The conjugated coefficients
ensure that the diagonal pairing is nonnegative:
\begin{equation*}
 p_\omega(z_\omega)
 =q^{-d/2}\frac{e_d(|v_1|^2,\ldots,|v_n|^2)}
 {\|v\|_2^d}
 \geq0,
\end{equation*}
where the expression is interpreted as zero when $v=0$.
Moreover, for $\|w\|_2=1$,
\[
 |p_\omega(w)|
 \leq\frac{q^{-d/2}}{d!}
       \bigg(\sum_i|v_iw_i|\bigg)^d
 \leq\frac{q_0^{-d/2}}{d!}\|g\|_2^d.
\]
Thus $\mathbb E\|p_\omega\|_\infty<\infty$.
The diagonal pairing is strictly positive with positive
probability (all coordinates may survive), so its expectation
is positive for every $n\geq d$. By the scalar-commutant
observation above and Theorem~\ref{thm:random-pair}, we have
\begin{equation}\label{eq:euclidean-pair-master}
 \lambda(\mathcal T_{d,n}^{\mathbb K})
 \leq D_{d,n}\frac{N_n}{A_n},
 \quad A_n=\mathbb E\,p_\omega(z_\omega),
 \quad N_n=\sup_{\|w\|_2=1}\mathbb E|p_\omega(w)|.
\end{equation}
We shall estimate the denominator $A_n$ from below and the
numerator $N_n$ from above.

\smallskip\noindent
\emph{Step 1: the diagonal normalization.}
At fixed $q$ let $L$ be the number of selected coordinates, so
$L$ has the binomial distribution with parameters $n,q$.
Conditionally on a set of $k\geq d$ selected coordinates, the
nonzero block of $v$ is a standard Gaussian vector in $\mathbb K^k$.
Write this vector as $R_kY$, where $R_k$ is its length and $Y$
is uniform on the sphere and independent of $R_k$.
For each squarefree monomial $Y_A$ of degree $d$,
$\mathbb E|Y_A|^2=1/\mathbb E R_k^{2d}$ by independence of the
Gaussian coordinates and radial independence. Thus the formula for $p_\omega(z_\omega)$ above gives
\[
 \mathbb E_q[p_\omega(z_\omega)\mid L=k]
 =q^{-d/2}B_k,
 \quad B_k=\binom{k}{d}\frac{\mathbb E R_k^d}{\mathbb E R_k^{2d}}.
\]
For $k<d$, set $B_k=0$. The Gaussian radial moment formulas and the
Gamma ratio estimate give $\mathbb E R_k^s=k^{s/2}
(1+O_{\mathbb K,s}(k^{-1}))$ for fixed $s=d,2d$.
Together with the binomial coefficient expansion, this yields
\[
 B_k\geq\frac{k^{d/2}}{d!}
       -C_{\mathbb K,d} k^{d/2-1}
 \quad(k\geq1).
\]
The finitely many $1\leq k<d$ are covered by increasing the constant.
The inequality holds at $k=0$ as well, with $k^0=1$ when $d=2$.

Since $d/2\geq1$, Jensen's inequality gives
$\mathbb E_q L^{d/2}\geq(qn)^{d/2}$. Also
$\mathbb E_q L^{d/2-1}=O_d((qn)^{d/2-1})$ when $qn\geq1$.
For a positive integer moment $m$ this follows by expanding the
moment of the sum of Bernoulli variables and grouping terms by the
number of distinct indices, giving $O_m(\sum_{j=1}^m(qn)^j)$.
A positive noninteger moment is bounded using the next integer
moment and H\"older's inequality, and the zeroth moment equals one.
It follows that
\[
 \mathbb E_qp_\omega(z_\omega)\geq
 \frac{n^{d/2}}{d!}\bigg(1-\frac{C_{\mathbb K,d}}{qn}\bigg).
\]
Since $qn\geq\sqrt n$ on the sampled interval, averaging gives
\begin{equation*}
 A_n\geq\frac{n^{d/2}}{d!}
       \left(1-C_{\mathbb K,d}n^{-1/2}\right).
\end{equation*}

\smallskip\noindent
\emph{Step 2: the off-diagonal norm.}
We now fix an arbitrary unit vector $w\in\mathbb K^n$ and
write
\[
 t_i=|w_i|^2,\quad t_i\geq0,\quad\sum_i t_i=1.
\]
Unlike the diagonal estimate, the bound must be uniform over
all such profiles, including highly concentrated ones.
At a fixed scale $q$, condition first on $\xi$ and average
over the Gaussian vector $g$. In the complex case the
conjugated Gaussian variables have the same law as the
original ones. Thus we may apply
Lemma~\ref{lem:gaussian-flat-sensitive} with coefficients
$a_i=\xi_iw_i$, for which $|a_i|^2=\xi_it_i$.
We obtain
\begin{align*}
 \mathbb E_g|p_\omega(w)|
 &\leq c_{\mathbb K,d}q^{-d/2}
 e_d(\xi\!\cdot t)^{1/2}\nonumber\\
 &\quad{}+C_{\mathbb K,d}q^{-d/2}
 e_d(\xi\!\cdot t)^{1/2}
 \kappa(\xi\!\cdot t)^{1/2}.
\end{align*}
The first term is the desired Gaussian-chaos contribution,
while the second is precisely the variance-weighted flatness
error controlled by the multiscale thinning theorem.
For the first term, each product of $d$ distinct coordinates
survives the thinning with probability $q^d$. Hence
\[
 \mathbb E_\xi e_d(\xi\!\cdot t)=q^de_d(t),
\]
and Jensen's inequality gives
\[
 \mathbb E_\xi e_d(\xi\!\cdot t)^{1/2}
 \leq \bigl(q^de_d(t)\bigr)^{1/2}
 \leq\frac{q^{d/2}}{\sqrt{d!}},
\]
where the last step uses the elementary symmetric polynomial
inequality $d!e_d(t)\leq(\sum_i t_i)^d=1$.
The normalization $q^{-d/2}$ again compensates exactly
for the thinning factor. Thus the first term contributes
at most $c_{\mathbb K,d}/\sqrt{d!}$, independently of both
$q$ and $w$.
For the second term, a fixed scale need not give a small
error uniformly in $w$. This is where averaging over
logarithmic scales enters. Restricting the nonnegative integral
in Theorem~\ref{thm:scale-thinning} to $[q_0,1]$ only decreases
it. With the probability measure $\nu$ fixed at the beginning of the proof, we have
\begin{align*}
 &\int_{q_0}^1q^{-d/2}
 \mathbb E_\xi\left[
 e_d(\xi\!\cdot t)^{1/2}
 \kappa(\xi\!\cdot t)^{1/2}\right]d\nu(q) \leq\frac{C_d\sqrt{1+\log n}}{\Lambda}
 =O_d((\log n)^{-1/2}).
\end{align*}
The bound is uniform over all $w$ on the sphere, since the
scale estimate is uniform over all probability vectors $t$.

Combining the two terms in the bound for $\mathbb E_g|p_\omega(w)|$ and averaging over $\xi$ and $q$, we conclude that
\[
 \mathbb E|p_\omega(w)|
 \leq\frac{c_{\mathbb K,d}}{\sqrt{d!}}
      +O_{\mathbb K,d}((\log n)^{-1/2}),
\]
uniformly for $\|w\|_2=1$. Taking the supremum over $w$ gives
\begin{equation*}
 N_n\leq\frac{c_{\mathbb K,d}}{\sqrt{d!}}
 \bigl(1+O_{\mathbb K,d}((\log n)^{-1/2})\bigr).
\end{equation*}
Crucially, no scale was chosen as a function of $w$; the
\emph{same distribution} of random pairs works simultaneously
for the supremum in \eqref{eq:euclidean-pair-master}.

\smallskip\noindent
\emph{Step 3: assembly.}
Inserting the lower bound for $A_n$ and the upper bound for $N_n$ into
\eqref{eq:euclidean-pair-master}, we obtain for all sufficiently
large $n$
\[
 \lambda(\mathcal T_{d,n}^{\mathbb K})
 \leq c_{\mathbb K,d}
       \frac{D_{d,n}\sqrt{d!}}{n^{d/2}}
       \frac{1+O_{\mathbb K,d}((\log n)^{-1/2})}
       {1-C_{\mathbb K,d}n^{-1/2}}.
\]
Here $D_{d,n}\sqrt{d!}/n^{d/2}\leq\sqrt{D_{d,n}}$ and
$n^{-1/2}=o((\log n)^{-1/2})$.
Thus the error in the diagonal normalization is of smaller
order than the multiscale error in the off-diagonal estimate.
The resulting projection has norm at most
\[
 c_{\mathbb K,d}\sqrt{D_{d,n}}
 \bigl(1+O_{\mathbb K,d}((\log n)^{-1/2})\bigr),
\]
which proves the quantitative upper estimate of Theorem~\ref{thm:euclidean-tetra}.
Together with the real and complex lower bounds already
proved, this establishes the limit in that theorem for $d\geq2$.

For $d=1$, no thinning is necessary. The tetrahedral space is
exactly the full space of linear forms. The classical formulas are
\[
 \lambda(\mathcal T_1(\ell_2^n(\mathbb R)))
 =\frac{n\,\Gamma(n/2)}{\sqrt\pi\,\Gamma((n+1)/2)},
\]
and
\[
 \lambda(\mathcal T_1(\ell_2^n(\mathbb C)))
 =\frac{n\,\Gamma(n)\Gamma(3/2)}{\Gamma(n+1/2)}.
\]
The first identity is the classical real Hilbert-space
projection-constant formula; see Gr\"unbaum \cite{Grunbaum1960}.
 The second is the case $d=1$ of
\eqref{eq:euclidean-complex-full}.
Dividing by $\sqrt n$ and applying the Gamma ratio asymptotic
gives $\sqrt{2/\pi}=c_{\mathbb R,1}$ and
$\sqrt\pi/2=c_{\mathbb C,1}$, respectively.
This completes the proof.
\end{proof}

\smallskip\noindent
\textbf{Recovery of the full real spherical limit.}
The tetrahedral result yields an alternative proof of the known
asymptotics in \cite[Theorem~2.12]{Representation}. Write
\[
 I_{d,n}=\int_{S_{\mathbb R}^{n-1}}|P_{d,n}(y_1)|
                  \,d\sigma_{\mathbb R,n}(y).
\]
The conditional Jensen estimate in the proof of
Proposition~\ref{prop:real-spherical-benchmark}, together with
\eqref{eq:euclidean-real-reverse}, gives
\[
 \frac{\mathbb E|\mathrm{He}_d(G)|}{\mathbb E\|g\|_2^d}
 \leq I_{d,n}\leq
 \frac{\lambda(\mathcal T_{d,n}^{\mathbb R})}{D_{d,n}}.
\]
Since $\mathbb E\|g\|_2^d\sim n^{d/2}$ and
$D_{d,n}\sim n^d/d!$, Theorem~\ref{thm:euclidean-tetra} makes
the two bounds asymptotically equal. Hence
\begin{equation*}
 \lim_{n\to\infty} n^{d/2}I_{d,n}=\mathbb E|\mathrm{He}_d(G)|.
\end{equation*}
By \eqref{eq:euclidean-harmonic-integral} and
$M_{d,n}\sim n^d/d!$, the leading norm of the degree-$d$ harmonic
projection is $n^{d/2}\mathbb E|\mathrm{He}_d(G)|/d!$.
As recalled in Section~\ref{subsec:euclidean-classical}, the full
invariant projection and the degree-$d$ harmonic projection differ
by a sum of lower-degree harmonic projections, whose total norm is
$O_d(n^{(d-2)/2})$ for $d\geq2$ (and zero for $d=1$).
Both projections are minimal, so the triangle inequality and its
reverse yield
\begin{equation}\label{eq:euclidean-real-full-limit}
 \lim_{n\to\infty}
 \frac{\lambda(\mathcal P_d(\ell_2^n(\mathbb R)))}
 {\sqrt{\dim\mathcal P_d(\ell_2^n(\mathbb R))}}
 =\frac{\mathbb E|\mathrm{He}_d(G)|}{\sqrt{d!}}.
\end{equation}
Thus the full real spherical limit follows from the tetrahedral
one and the classical invariant-kernel formulas.

\subsection{Orthogonal versus minimal tetrahedral projections}
\label{subsec:quadratic-contrast}

The preceding theorem constructs asymptotically sharp projections
without identifying them with the $L^2$-orthogonal projection.
We now reduce the norm of the latter, in every fixed degree, to a
Gaussian extremal problem.
In degree two this problem reveals a contrast between the
real and complex scalar fields. We shall also show that complex
nonminimality persists in every higher degree.

Let $\Pi_{d,n}^{\mathbb K}$ denote the $L^2(\sigma_{\mathbb K,n})$-
orthogonal projection from $C(S_{\mathbb K}^{n-1};\mathbb K)$ onto
$\mathcal T_{d,n}^{\mathbb K}$. We retain the notation
$\mathcal G_{\mathbb K,d}(a)$ for the first absolute moment of
the squarefree Gaussian chaos introduced before
Lemma~\ref{lem:gaussian-flat-sensitive}.

\begin{proposition}[Gaussian extremal representation]
\label{prop:quadratic-orthogonal-formula}
For every $n\geq d\geq1$, with $g=(g_1,\ldots,g_n)$,
\begin{equation}\label{eq:orthogonal-general-formula}
 \|\Pi_{d,n}^{\mathbb K}\|
 =\frac{\mathbb E\|g\|_2^{2d}}{\mathbb E\|g\|_2^d}
 \sup_{\substack{a\in\mathbb K^n\\\|a\|_2=1}}\mathcal G_{\mathbb K,d}(a).
\end{equation}
In particular, for $d=2$,
\begin{equation}\label{eq:quadratic-orthogonal-formula}
 \|\Pi_{2,n}^{\mathbb R}\|
 =(n+2)\sup_{\|a\|_2=1}\mathcal G_{\mathbb R,2}(a),\quad
 \|\Pi_{2,n}^{\mathbb C}\|
 =(n+1)\sup_{\|a\|_2=1}\mathcal G_{\mathbb C,2}(a).
\end{equation}
For every fixed $d$, the normalized norms have the limit
\begin{equation}\label{eq:orthogonal-gaussian-limit}
 \lim_{n\to\infty}\frac{\|\Pi_{d,n}^{\mathbb K}\|}{\sqrt{D_{d,n}}}
 =\sqrt{d!}\sup_{m\geq d}
 \sup_{\substack{a\in\mathbb K^m\\\|a\|_2=1}}\mathcal G_{\mathbb K,d}(a).
\end{equation}
\end{proposition}

\begin{proof}
Distinct squarefree monomials are orthogonal for spherical measure,
by coordinate signs or phases. Write $g=RY$ with $R=\|g\|_2$ and
$Y$ uniform on the sphere and independent of $R$. Since
$\mathbb E|g_A|^2=1$, the common squared $L^2$-norm of the
squarefree monomials is
\[
 \int |y_A|^2\,d\sigma_{\mathbb K,n}(y)=\frac{1}{\mathbb ER^{2d}}.
\]
The reproducing kernel of the orthogonal projection is therefore
\[
 k(x,y)=\mathbb ER^{2d}\sum_{|A|=d}x_A\overline{y_A}.
\]
The operator norm is the supremum of the $L^1$-norms of its kernel
slices: equality follows by approximating the conjugate phase
(or sign) of a slice by continuous functions of modulus at most one.
Radial independence, homogeneity, and invariance of the Gaussian
law under conjugation give
\[
 \int\Big|\sum_{|A|=d}x_A\overline{y_A}\Big|
 \,d\sigma_{\mathbb K,n}(y)=\frac{\mathcal G_{\mathbb K,d}(x)}{\mathbb ER^d},
 \quad \|x\|_2=1.
\]
This proves \eqref{eq:orthogonal-general-formula}. For $d=2$,
$\mathbb ER^2=n$, while $\mathbb ER^4=n(n+2)$ over $\mathbb R$
and $n(n+1)$ over $\mathbb C$, giving
\eqref{eq:quadratic-orthogonal-formula}.

For fixed $d$, the Gaussian radial moments satisfy
$\mathbb ER^k\sim n^{k/2}$ for $k=d,2d$, by the Gamma ratio
asymptotic. Also $D_{d,n}\sim n^d/d!$.
The profile suprema in \eqref{eq:orthogonal-general-formula}
are nondecreasing in $n$ (append a zero coordinate) and bounded
by $1/\sqrt{d!}$, since orthogonality and the collision estimate
imply $\mathcal G_{\mathbb K,d}(a)\leq\sqrt{e_d(|a|^2)}\leq1/\sqrt{d!}$
for unit vectors. Their limit is thus the supremum over all
finite profiles, proving \eqref{eq:orthogonal-gaussian-limit}.
\end{proof}

In view of Theorem~\ref{thm:euclidean-tetra}, the orthogonal
projections are asymptotically minimal, in the sense that their
norms divided by the corresponding projection constants tend to
one, if and only if
\begin{equation}\label{eq:orthogonal-minimality-criterion}
 \sup_{m\geq d}\sup_{\substack{a\in\mathbb K^m\\\|a\|_2=1}}
 \mathcal G_{\mathbb K,d}(a)=\frac{c_{\mathbb K,d}}{\sqrt{d!}}.
\end{equation}
Flat unit vectors $n^{-1/2}(1,\ldots,1)$ always recover the
right-hand side by Proposition~\ref{prop:gaussian-chaos}.
The question is whether more concentrated coefficient profiles
can exceed this benchmark.

In real degree two, the answer is negative, as follows from a
sharp comparison for weighted sums of chi-square variables.
We give the proof because it controls all coefficient profiles.

\begin{lemma}[Weighted chi-square comparison]
\label{lem:quadratic-chi-square}
Let $U,V_1,\ldots,V_m$ be independent standard real Gaussians.
If $q_j\geq0$, $\sum_jq_j=1$, and $\rho=\sum_jq_j^2$, then
\begin{equation*}
 \mathbb E\bigg|U^2-\sum_{j=1}^mq_jV_j^2\bigg|
 \leq\sqrt{1+\rho}\,\mathbb E|G^2-1|.
\end{equation*}
\end{lemma}

\begin{proof}
Let $X=U^2$, $Y=\sum_jq_jV_j^2$, and
$h(y)=\mathbb E(X-y)_+$ for $y\geq0$.  Since $X$ and $Y$ are
independent and have the same mean one,
\[
 \tfrac12\mathbb E|X-Y|=\mathbb Eh(Y),\quad
 \tfrac12\mathbb E|G^2-1|=h(1).
\]
The density of $X$ and the Laplace representation of $x^{-1/2}$
give, by Tonelli's theorem,
\[
 h(y)=\frac1{\pi\sqrt2}
 \int_0^\infty\frac{u^{-1/2}}{(u+1/2)^2}
   e^{-(u+1/2)y}\,du.
\]
Thus $h$ is a positive mixture of exponentials.

For $s>0$, independence and convexity of
$t\mapsto\log(1+2st)/t=\int_0^{2s}(1+vt)^{-1}\,dv$
show, by Jensen with weights $q_j$, that
\[
 \mathbb Ee^{-sY}=\prod_j(1+2sq_j)^{-1/2}
 \leq(1+2s\rho)^{-1/(2\rho)}.
\]
(The function is extended continuously at $t=0$.)  The right
side is the Laplace transform of a gamma variable
$Y_\rho$ with shape $1/(2\rho)$ and scale $2\rho$.
The positive Laplace representation consequently implies
$\mathbb Eh(Y)\leq\mathbb Eh(Y_\rho)$.

To evaluate the latter quantity let
$A\sim\operatorname{Gamma}(1/2,1)$ and
$B\sim\operatorname{Gamma}(1/(2\rho),1)$ be independent, so
$X\stackrel{\mathrm{law}}=2A$ and
$Y_\rho\stackrel{\mathrm{law}}=2\rho B$.  The variable
$R=A/(A+B)$ has the beta distribution with parameters
$1/2$ and $1/(2\rho)$.  Writing $f_R$ for its density and
$c=\rho/(1+\rho)$, elementary beta integration gives
\begin{equation}\label{eq:quadratic-beta-positive-part}
 \mathbb Eh(Y_\rho)
 =\frac{2\rho}{1+\rho}f_R(c)
 =\frac{2\sqrt\rho\,(1+\rho)^{1/2-1/(2\rho)}}
 {B(1/2,1/(2\rho))}.
\end{equation}
Here is the beta integral needed in this step. Put
$a=1/2$ and $b=1/(2\rho)$, so $c=a/(a+b)$. Differentiating
$t^a(1-t)^b$ gives
\[
 \frac{d}{dt}\bigl(t^a(1-t)^b\bigr)
 =-(a+b)(t-c)t^{a-1}(1-t)^{b-1}.
\]
Since this expression vanishes at $t=1$, integration from $c$ to
$1$ yields, with $f_R(t)=t^{a-1}(1-t)^{b-1}/B(a,b)$,
\[
 \mathbb E(R-c)_+
 =\int_c^1(t-c)f_R(t)\,dt
 =\frac{c^a(1-c)^b}{(a+b)B(a,b)}
 =\frac{c(1-c)f_R(c)}{a+b}.
\]
Finally $X-Y_\rho=2(A+B)(1+\rho)(R-c)$; independence of
the beta ratio and the gamma sum and
$\mathbb E(A+B)=a+b$ show that
$\mathbb Eh(Y_\rho)=2(1+\rho)c(1-c)f_R(c)$.
Inserting $c=\rho/(1+\rho)$ proves the first equality in
\eqref{eq:quadratic-beta-positive-part}, and the beta density gives the second equality.

We claim that $\mathbb Eh(Y_\rho)\leq\sqrt{1+\rho}\,h(1)$. Indeed $h(1)=2(2\pi)^{-1/2}e^{-1/2}$.  With
$x=1/(2\rho)$, insertion of the beta density in
\eqref{eq:quadratic-beta-positive-part} shows that this claim
is equivalent to
\[
 L(x):=\log\frac{\Gamma(x+1/2)}{\sqrt x\,\Gamma(x)}
 -x\log\bigg(1+\frac1{2x}\bigg)+\frac12\leq0,
 \quad x\geq\tfrac12.
\]
The gamma-ratio asymptotics give $L(x)\to0$ as $x\to\infty$.
If $\psi=(\log\Gamma)'$, differentiation yields
\[
 L'(x)=\int_x^{x+1/2}
 \left(\psi'(y)-\frac1y-\frac1{2y^2}\right)dy.
\]
The series $\psi'(y)=\sum_{k\geq0}(y+k)^{-2}$ and the
trapezoidal inequality for the convex function
$t\mapsto(y+t)^{-2}$ show
$\psi'(y)\geq1/y+1/(2y^2)$.  Hence $L'$ is nonnegative;
since $L$ tends to zero, $L\leq0$ as required.
Combining these inequalities and multiplying by two proves the lemma.
\end{proof}

\begin{corollary}
\label{cor:quadratic-real-gaussian}
For any $n\geq1$ and $a\in\mathbb R^n$,
\begin{equation*}
 \mathbb E\bigg|\sum_{i<j}a_i a_jg_i g_j\bigg|
 \leq c_{\mathbb R,2}
 \sqrt{e_2(a_1^2,\ldots,a_n^2)}.
\end{equation*}
The constant is optimal among constants valid for all dimensions
and coefficient vectors.
\end{corollary}

\begin{proof}
By homogeneity it suffices to consider a real unit vector $a$.
With $D=\operatorname{diag}(a_1^2,\ldots,a_n^2)$ and
$A=aa^{\mathsf T}-D$, write
\[
 2\sum_{i<j}a_ia_jg_ig_j=g^{\mathsf T}Ag,
 \quad\operatorname{tr}A=0.
\]
For $v\perp a$, $v^{\mathsf T}Av=-v^{\mathsf T}Dv\leq0$;
thus $A$ has at most one positive eigenvalue. If $A=0$ the
inequality is immediate. Otherwise its zero trace gives one
positive eigenvalue $\alpha>0$ and negative eigenvalues
$-\beta_j$, with $\sum_j\beta_j=\alpha$.
Put $q_j=\beta_j/\alpha$ and $\rho=\sum_jq_j^2$.
Orthogonal invariance of the Gaussian law and
Lemma~\ref{lem:quadratic-chi-square} give
\[
 \mathcal G_{\mathbb R,2}(a)
 \leq\frac\alpha2\sqrt{1+\rho}\,\mathbb E|G^2-1|.
\]
Since
\[
 \alpha^2(1+\rho)=\operatorname{tr}(A^2)
 =1-\sum_i a_i^4=2e_2(a_1^2,\ldots,a_n^2),
\]
this is exactly the claimed bound.
At the flat unit vectors $a=n^{-1/2}(1,\ldots,1)$, the ratio
$\mathcal G_{\mathbb R,2}(a)/\sqrt{e_2(|a|^2)}$ tends to
$c_{\mathbb R,2}$ by Proposition~\ref{prop:gaussian-chaos} and
$e_2(n^{-1},\ldots,n^{-1})\to1/2$. This proves optimality.
\end{proof}

In the complex case, seven equal nonzero coordinates
 provide an explicit profile that exceeds the flat benchmark. The preceding inequality and an
explicit calculation for this profile yield the following contrast.

\begin{theorem}[Quadratic contrast]\label{thm:quadratic-contrast}
The real quadratic orthogonal projections are asymptotically minimal:
\begin{equation*}
 \lim_{n\to\infty}
 \frac{\|\Pi_{2,n}^{\mathbb R}\|}{\sqrt{\binom n2}}
 =\frac{\mathbb E|G^2-1|}{\sqrt2}
 =\frac{2}{\sqrt{\pi e}}=c_{\mathbb R,2}.
\end{equation*}
Over the complex field, in contrast,
\begin{equation*}
 \lim_{n\to\infty}
 \frac{\|\Pi_{2,n}^{\mathbb C}\|}{\sqrt{\binom n2}}
 \geq c_*>\frac1{\sqrt2}=c_{\mathbb C,2},
\end{equation*}
where the explicit constant is
\[
 c_* =\frac{3\sqrt2}{7}\left(
 \frac{9447}{9800}
 +\frac{9941}{19600\sqrt{35}}\log(6+\sqrt{35})\right)
 =0.7130136441\ldots.
\]
Consequently the orthogonal projection is not asymptotically
minimal on $\mathcal T_{2,n}^{\mathbb C}$.
\end{theorem}

\begin{proof}[Proof of the real assertion]
Corollary~\ref{cor:quadratic-real-gaussian} gives, for every unit
vector $a$,
\[
 \mathcal G_{\mathbb R,2}(a)\leq \frac{c_{\mathbb R,2}}{\sqrt2}
 =\frac12\mathbb E|G^2-1|.
\]
Flat unit vectors attain this bound asymptotically. Thus
\eqref{eq:orthogonal-gaussian-limit} gives the limit for real scalars, using
$\mathbb E|G^2-1|=4(2\pi)^{-1/2}e^{-1/2}$.
Theorem~\ref{thm:euclidean-tetra} gives the matching minimal
projection limit.
\end{proof}

\begin{proof}[Proof of the complex assertion]
For $n\geq7$ choose the unit vector supported on the first
seven coordinates,
\[
 a^{[7]}=\frac1{\sqrt7}(1,1,1,1,1,1,1,0,\ldots,0),
 \quad \Xi_7=\frac17\sum_{1\leq i<j\leq7}g_ig_j.
\]
The matrix $(J_7-I_7)/7$, where $J_7$ is the all-ones matrix,
has eigenvalues $6/7$ once and $-1/7$ six times.  A real
orthogonal diagonalization also preserves the standard complex
Gaussian law, so
\begin{equation*}
 \Xi_7\ \stackrel{\mathrm{law}}=
 \frac1{14}\bigg(6U^2-\sum_{j=1}^6V_j^2\bigg),
\end{equation*}
where $U,V_1,\ldots,V_6$ are independent standard circular complex
Gaussians.

We recall the elementary distributional identity
\begin{equation*}
 \sum_{j=1}^m V_j^2\ \stackrel{\mathrm{law}}=
 2\sqrt H\,Z,
 \quad H\sim\operatorname{Gamma}(m/2,1),
\end{equation*}
with $H$ and the standard circular Gaussian $Z$ independent.
Indeed, for the real-frequency characteristic function
$\phi_X(\zeta)=\mathbb E\exp(i\operatorname{Re}(\zeta X))$,
circular invariance and the Gaussian integral give
$\phi_{V_1^2}(\zeta)=(1+|\zeta|^2)^{-1/2}$.  The characteristic
function of the left side is therefore
$(1+|\zeta|^2)^{-m/2}$; conditionally on $H$, that of
$2\sqrt H Z$ is $\exp(-H|\zeta|^2)$, whose average is the same.

Applying this identity to the two independent parts of the representation of $\Xi_7$ above, we obtain, with
independent $A\sim\operatorname{Gamma}(1/2,1)$ and
$B\sim\operatorname{Gamma}(3,1)$,
\[
 \Xi_7\ \stackrel{\mathrm{law}}=
 \frac17\sqrt{36A+B}\,Z.
\]
As $\mathbb E|Z|=\sqrt\pi/2$, beta--gamma factorization for
$S=A+B$ and $R=A/(A+B)$ yields
\[
 S\sim\operatorname{Gamma}(7/2,1),\quad
 R\sim\operatorname{Beta}(1/2,3),\quad S\ \text{independent of }R.
\]
Using $36A+B=S(1+35R)$ and
$\mathbb E\sqrt S=\Gamma(4)/\Gamma(7/2)$, followed by
$r=u^2$ in the beta density, we find
\[
 \mathbb E|\Xi_7|=\frac37J,\quad
 J=\int_0^1(1-u^2)^2\sqrt{1+35u^2}\,du.
\]
An elementary evaluation of the integral gives
\begin{equation*}
 J=\frac{9447}{9800}
   +\frac{9941}{19600\sqrt{35}}\log(6+\sqrt{35}).
\end{equation*}
For completeness, put
$K_m(a)=\int_0^a t^{2m}\sqrt{1+t^2}\,dt$.  Then
\[
 K_0(a)=\tfrac12\bigl(a\sqrt{1+a^2}+\operatorname{arsinh}a\bigr),
 \quad K_m(a)=\frac{a^{2m-1}(1+a^2)^{3/2}}
 {2(m+1)}-\frac{2m-1}{2(m+1)}K_{m-1}(a),
\]
for $m\geq1$.  Substitution $t=\sqrt{35}u$ shows that
$J=K_0(\sqrt{35})/\sqrt{35}
-2K_1(\sqrt{35})/35^{3/2}+K_2(\sqrt{35})/35^{5/2}$,
proving the closed form of $J$.

The strict inequality needed below has an exact rational
certificate.  Since
$\sqrt{35}<71/12$ and
$\log(6+\sqrt{35})>\log11>19/8$, we get
\[
 J>\frac{9447}{9800}
  +\frac{9941}{19600}\frac{57}{142}
  =\frac{649917}{556640}>\frac76.
\]
The logarithmic bound follows, for example, by keeping the first
eight positive terms in
$\log 11=2\sum_{j\geq0}(5/6)^{2j+1}/(2j+1)$;
the resulting rational sum exceeds $19/8$.
Hence $\mathbb E|\Xi_7|=3J/7>1/2$.

By \eqref{eq:quadratic-orthogonal-formula},
$\|\Pi_{2,n}^{\mathbb C}\|\geq(n+1)\mathbb E|\Xi_7|$ for all
$n\geq7$.  Dividing by $\sqrt{\binom n2}$ and letting $n$
tend to infinity gives the lower bound
$\sqrt2\,\mathbb E|\Xi_7|=c_*$ in the statement of Theorem~\ref{thm:quadratic-contrast}. Theorem~\ref{thm:euclidean-tetra}
gives the normalized \emph{minimal} projection limit $1/\sqrt2$.
Numerically $c_*-1/\sqrt2\approx 0.00591$.
The choice of seven equal nonzero coordinates provides a convenient
explicit, rigorously certified witness; no optimality among
coefficient profiles, or minimality of the support size, is claimed.
\end{proof}

The real quadratic estimates also yield a quantitative
conclusion. Combining \eqref{eq:euclidean-real-finite-lower}
for $d=2$, \eqref{eq:quadratic-orthogonal-formula}, and
Corollary~\ref{cor:quadratic-real-gaussian}, and using
\[
 e_2(a_1^2,\ldots,a_n^2)\leq\frac12\left(1-\frac1n\right)
 \qquad(\|a\|_2=1),
\]
we obtain, for $n\geq2$,
\begin{equation*}
\begin{aligned}
 \frac{n-1}{2}\,\mathbb E|G^2-1|
 \leq\lambda(\mathcal T_{2,n}^{\mathbb R})\leq\|\Pi_{2,n}^{\mathbb R}\|\leq\frac{n+2}{2}\sqrt{1-\frac1n}\,
             \mathbb E|G^2-1|.
\end{aligned}
\end{equation*}
In particular, both norms equal
$n\mathbb E|G^2-1|/2+O(1)$, and
\[
 \frac{\|\Pi_{2,n}^{\mathbb R}\|}
 {\lambda(\mathcal T_{2,n}^{\mathbb R})}
 =1+O(1/n).
\]
No finite-dimensional equality between the two norms
is asserted.

We now turn to the complex case in higher degrees.
While the seven-coordinate example above provides an
explicit gap in degree two, a different construction
works simultaneously for all degrees $d\geq3$.
The idea is to single out one coordinate and distribute
the remaining Euclidean mass evenly among an increasing
number of coordinates.

\begin{theorem}[Complex nonminimality in higher degrees]
\label{thm:complex-orthogonal-nonminimal}
For each fixed $d\geq3$,
\begin{equation*}
 \lim_{n\to\infty}
 \frac{\|\Pi_{d,n}^{\mathbb C}\|}
 {\lambda(\mathcal T_{d,n}^{\mathbb C})}>1.
\end{equation*}
\end{theorem}

\begin{proof}
Fix $d\geq3$. In view of
\eqref{eq:orthogonal-minimality-criterion}, it suffices to
construct a unit profile whose Gaussian moment strictly
exceeds $\Gamma(1+d/2)/d!$.

For $0<s<1$, put $t=(1-s^2)^{1/2}$ and consider
the unit vectors
\[
 a^{(m)}=\bigl(s,t/\sqrt m,\ldots,t/\sqrt m\bigr)
 \in\mathbb C^{m+1}.
\]
Let $g_0,g_1,\ldots,g_m$ be independent standard circular
Gaussians and put
\[
 u=m^{-1/2}(1,\ldots,1),\qquad
 S_m=m^{-1/2}\sum_{j=1}^m g_j.
\]
Separating the terms containing the distinguished
coordinate, we write the associated squarefree chaos as
\[
 t^d V_{d,u}+st^{d-1}g_0V_{d-1,u},
\]
where $V_{k,u}$ is the Gaussian chaos of
Section~\ref{sec:tools} formed from $g_1,\ldots,g_m$.

By Proposition~\ref{prop:gaussian-chaos} and the
independence of $g_0$ from the remaining variables,
the $L^2$ distance between this chaos and
\[
 \frac{t^d}{d!}S_m^d
 +\frac{st^{d-1}}{(d-1)!}g_0S_m^{d-1}
\]
tends to zero as $m\to\infty$.
Since $(g_0,S_m)$ has the same law for every $m$, we obtain
\begin{equation}\label{eq:complex-one-coordinate-limit}
 \lim_{m\to\infty}\mathcal G_{\mathbb C,d}(a^{(m)})
 =F_d(s):=\mathbb E\left|
 \frac{t^d}{d!}Z^d
 +\frac{st^{d-1}}{(d-1)!}g_0Z^{d-1}\right|,
\end{equation}
where $Z$ is a standard circular Gaussian independent
of $g_0$.

We shall show that $F_d(s)>F_d(0)$ for all sufficiently
small $s>0$. To this end, put
\[
 h(b)=\mathbb E|1+bg_0|,\qquad b\geq0.
\]
The angular mean admits the expansion
\[
 \frac1{2\pi}\int_0^{2\pi}|1+re^{i\theta}|\,d\theta
 =1+\frac{r^2}{4}+\frac{r^4}{64}+O(r^6)
 \qquad(r\downarrow0).
\]
Indeed, for $0\leq r<1$, multiplying the binomial
series for $(1+re^{i\theta})^{1/2}$ and
$(1+re^{-i\theta})^{1/2}$ and integrating termwise
gives
\[
 \frac1{2\pi}\int_0^{2\pi}|1+re^{i\theta}|\,d\theta
 =\sum_{k\geq0}\binom{1/2}{k}^{\!2}r^{2k}.
\]
The error after the fourth-order term is bounded
by $Cr^6$ for $0\leq r\leq1/2$.
Since the angular mean is bounded by $1+r$, the same
error bound, with a larger constant, holds for all
$r\geq0$.

By circular invariance, we may apply this expansion
with $r=b|g_0|$ and take expectations.
Using
\[
 \mathbb E|g_0|^2=1,\qquad
 \mathbb E|g_0|^4=2,\qquad
 \mathbb E|g_0|^6<\infty,
\]
we obtain
\[
 h(b)=1+\frac{b^2}{4}+\frac{b^4}{32}+O(b^6)
 \qquad(b\downarrow0).
\]
In particular, the function
\[
 \eta(b)=
 \frac{h(b)-1-b^2/4}{b^4},\qquad b>0,
\]
is bounded on $(0,\infty)$ and satisfies
$\eta(b)\to1/32$ as $b\downarrow0$.
Boundedness away from zero follows from
$h(b)\leq1+b\mathbb E|g_0|$.

Conditioning on $Z$ in
\eqref{eq:complex-one-coordinate-limit} and using
circular invariance of $g_0$, we obtain, with $R=|Z|$,
\[
 F_d(s)=\frac{t^d}{d!}\,
 \mathbb E\left[
 R^d h\left(\frac{ds}{tR}\right)\right].
\]
Consequently,
\[
 \frac{d!F_d(s)}{t^d}
 =\mathbb ER^d
  +\frac{d^2s^2}{4t^2}\mathbb ER^{d-2}
  +\frac{d^4s^4}{t^4}
    \mathbb E\left[
       R^{d-4}\eta\left(\frac{ds}{tR}\right)
    \right].
\]
Here the restriction $d\geq3$ is essential:
\[
 \mathbb ER^{d-4}=\Gamma(d/2-1)<\infty.
\]
Since $\eta$ is bounded, dominated convergence gives
\[
 \lim_{s\downarrow0}
 \mathbb E\left[
 R^{d-4}\eta\left(\frac{ds}{tR}\right)
 \right]
 =\frac1{32}\mathbb ER^{d-4}.
\]
Thus
\[
 \frac{d!F_d(s)}{t^d}
 =\mathbb ER^d
  +\frac{d^2s^2}{4t^2}\mathbb ER^{d-2}
  +\frac{d^4s^4}{32t^4}\mathbb ER^{d-4}
  +o(s^4).
\]
The moment identity
$\mathbb ER^k=\Gamma(1+k/2)$ for $k>-2$
and the Gamma recursion now yield
\[
 \frac{d!F_d(s)}{\Gamma(1+d/2)}
 =t^d\left(
 1+\frac{ds^2}{2t^2}
 +\frac{d^3s^4}{8(d-2)t^4}
 +o(s^4)\right).
\]
Substituting $t=(1-s^2)^{1/2}$ and expanding at $s=0$,
we see that the second-order terms cancel and
\begin{equation*}
 F_d(s)=\frac{\Gamma(1+d/2)}{d!}
 \left(1+\frac{d(d-1)}{2(d-2)}s^4+o(s^4)\right).
\end{equation*}
Since the fourth-order coefficient is strictly positive,
\[
 F_d(s)>F_d(0)=\frac{\Gamma(1+d/2)}{d!}
\]
for all sufficiently small $s>0$.

Fix such an $s$. By
\eqref{eq:complex-one-coordinate-limit}, choosing $m$
sufficiently large gives a finite unit profile
$a^{(m)}$ satisfying
\[
 \mathcal G_{\mathbb C,d}(a^{(m)})
 >\frac{\Gamma(1+d/2)}{d!}.
\]
The conclusion, including the existence of the limit in the statement of the theorem, now follows
from Proposition~\ref{prop:quadratic-orthogonal-formula}
and Theorem~\ref{thm:euclidean-tetra}.
\end{proof}

Taken together, Theorems~\ref{thm:quadratic-contrast}
and~\ref{thm:complex-orthogonal-nonminimal} show that
the orthogonal projection onto the tetrahedral space
on the complex Euclidean sphere is not asymptotically
minimal in any degree $d\geq2$.
Over the real field, asymptotic minimality holds in
degree two, while for $d\geq3$ it remains open whether
concentrated profiles can improve the flat benchmark
in \eqref{eq:orthogonal-minimality-criterion}.

\section{Intermediate \texorpdfstring{$\ell_r$}{ell-r}-balls: the complex case and the real case}
\label{sec:intermediate}

Fix $2<r<\infty$ throughout this section. For $n\geq2$, the natural
linear isometries of $\ell_r^n$ do not act transitively on its sphere.
The scaled torus
$n^{-1/r}\mathbb T^n$ and the scaled Boolean vertex set
$n^{-1/r}\{-1,1\}^n$ remain on the unit sphere and supply the
sampling measures used below.  The decisive geometric fact is
\[
 \|x\|_\infty\leq1,\quad
 \|x\|_2\leq n^{1/2-1/r}\quad(x\in B_r^n(\mathbb K)).
\]
Put $M_n=n^{1/2-1/r}$. The common geometric normalization
for the two upper bounds is
\begin{equation}\label{eq:intermediate-rescaling}
 v=\frac{x}{M_n},\quad \|v\|_2\leq1,
 \quad \|v\|_\infty\leq M_n^{-1},
 \quad n^{d/r}M_n^d=n^{d/2}.
\end{equation}
The maximal Euclidean norm $M_n$ is attained at the flat vector
$n^{-1/r}(1,\ldots,1)$. For fixed $r>2$, we have $M_n\to\infty$,
so the rescaled balls consist uniformly of vectors with small
coordinates. At $r=2$, however, $M_n=1$, which explains why this
argument does not replace the multiscale method on Euclidean spheres.

We shall use the following elementary consequence of homogeneity
in both scalar fields. Suppose $F_n$ is positively homogeneous of
degree $d\geq1$, uniformly bounded on the Euclidean unit spheres,
and $F_n(u)=b+o(1)$ there, uniformly as $\|u\|_\infty\to0$.
Then, uniformly for $\|v\|_2\leq1$,
\begin{equation}\label{eq:intermediate-homogeneous-transfer}
F_n(v)=b\|v\|_2^d+o(1),  \quad \|v\|_\infty\to0.
\end{equation}
Indeed, writing $s=\|v\|_2$ and $\delta=\|v\|_\infty$, the error
is $O(\delta^{d/2})$ if $s\leq\sqrt\delta$, by the uniform bound
and homogeneity. Otherwise $u=v/s$ satisfies
$\|u\|_\infty\leq\sqrt\delta$, and the unit-sphere estimate applies.

\subsection{The complex upper bound from the flat torus}
\label{subsec:intermediate-complex-upper}

We retain the two index sets in \eqref{eq:torus-index-sets}, but
consider the corresponding spaces on $B_r^n(\mathbb C)$.
Write $\gamma=(\gamma_1,\ldots,\gamma_n)$ for the Steinhaus coordinate vector on $\mathbb T^n$ with normalized Haar measure.
For $f\in C(B_r^n(\mathbb C);\mathbb C)$ define
\begin{equation}\label{eq:intermediate-complex-projection}
 (Q_{r,n}f)(x)=n^{d/r}\int_{\mathbb T^n}
 f(n^{-1/r}\gamma)
 \sum_{\alpha\in I}x^\alpha\overline{\gamma^\alpha}\,d\gamma, \quad x\in B_r^n(\mathbb C).
\end{equation}
The scaled torus belongs to the ball, and character
orthogonality shows directly that this is a projection onto the
chosen polynomial space.  For every $x\in B_r^n(\mathbb C)$,
the functional $f\mapsto(Q_{r,n}f)(x)$ has norm equal to the
total variation of the measure in \eqref{eq:intermediate-complex-projection}.
Consequently
\begin{equation*}
 \|Q_{r,n}\|=n^{d/r}\sup_{x\in B_r^n(\mathbb C)}
 \mathbb E_\gamma\bigg|\sum_{\alpha\in I}x^\alpha\gamma^\alpha\bigg|.
\end{equation*}
In particular, Fourier orthogonality proves the projection
property for the full homogeneous space without a scalar-commutant
assumption.

\begin{lemma}
\label{lem:intermediate-complex-flat}
Let $I$ be either index set in \eqref{eq:torus-index-sets} and
$S_v=\sum_{j=1}^n v_j\gamma_j$, where $\gamma_j$ are the Steinhaus variables on $\mathbb T^n$. For every $v\in\mathbb C^n$ and $d\geq2$,
\begin{equation}\label{eq:intermediate-complex-squarefree}
 \biggl\|\sum_{\alpha\in I}v^\alpha\gamma^\alpha
             -\frac{S_v^d}{d!}\biggr\|_2
 \leq\|v\|_\infty\|v\|_2^{d-1}.
\end{equation}
The difference vanishes identically when $d=1$. For every fixed
$d\geq1$,
\begin{equation}\label{eq:intermediate-complex-clt}
 \lim_{\delta\downarrow0}
 \sup_{\substack{n\geq d,\ \|v\|_2\leq1\\
                 \|v\|_\infty\leq\delta}}
 \bigg|\mathbb E\bigg|\sum_{\alpha\in I}v^\alpha\gamma^\alpha\bigg|
        -\frac{\Gamma(1+d/2)}{d!}\|v\|_2^d\bigg|=0.
\end{equation}
The supremum is taken over both choices of $I$.
If $d=2k$ is even, there is also the pointwise bound
\begin{equation}\label{eq:intermediate-complex-even-bound}
 \mathbb E\bigg|\sum_{\alpha\in I}v^\alpha\gamma^\alpha\bigg|
 \leq\frac{\Gamma(1+d/2)}{d!}\|v\|_2^d
       +\|v\|_\infty\|v\|_2^{d-1}.
\end{equation}
\end{lemma}

\begin{proof}
Put $t_j=|v_j|^2$. The squarefree monomials in
$S_v^d/d!$ have coefficient one, just as in either index set.
At a repeated-index multiindex the difference coefficient is
$-1/\alpha!$ in the tetrahedral case and $1-1/\alpha!$ in
the full homogeneous case, and hence has modulus at most one.
Orthogonality of the torus characters therefore gives
\[
 \bigg\|\sum_{\alpha\in I}v^\alpha\gamma^\alpha
                   -\frac{S_v^d}{d!}\bigg\|_2^2
 \leq \sum_{\substack{|\alpha|=d\\\max_j\alpha_j\geq2}}t^\alpha
 \leq \Big(\sum_{j=1}^n t_j^2\Big)
             \sum_{|\beta|=d-2}t^\beta,
\]
where the second inequality follows by selecting an
index repeated in $\alpha$ and removing two copies of it.
Since $\sum_{|\beta|=d-2}t^\beta\leq(\sum_j t_j)^{d-2}$ and
$\sum_jt_j^2\leq\|v\|_\infty^2\|v\|_2^2$, this proves
\eqref{eq:intermediate-complex-squarefree}.

For $\|u\|_2=1$, Lemma~\ref{lem:uniform-gaussian-expectation}
with $\Phi(z)=|z|^d$, together with
\eqref{eq:intermediate-complex-squarefree}, gives
\[
 \mathbb E_\gamma\bigg|\sum_{\alpha\in I}u^\alpha\gamma^\alpha\bigg|
 =\frac{\Gamma(1+d/2)}{d!}+o_d(1),
 \quad \|u\|_\infty\to0,
\]
uniformly in $n$ and $I$. The left-hand side is at most one
on the Euclidean unit sphere, by character orthogonality and
$\sum_{\alpha\in I}|u|^{2\alpha}\leq(\sum_j|u_j|^2)^d=1$.
Thus \eqref{eq:intermediate-homogeneous-transfer} gives
\eqref{eq:intermediate-complex-clt} for both index sets.

For the quantitative estimate, character orthogonality yields,
for every $k\geq1$,
\[
 \mathbb E_\gamma|S_v|^{2k}
 =\sum_{|\alpha|=k}\left(\frac{k!}{\alpha!}\right)^2
                        |v|^{2\alpha}
 \leq k!\|v\|_2^{2k}.
\]
Finally, if $d=2k$, the preceding moment inequality with
this value of $k$ gives
$\mathbb E|S_v|^d\leq\Gamma(1+d/2)\|v\|_2^d$.
The triangle inequality in $L^1$ and
\eqref{eq:intermediate-complex-squarefree} now imply
\eqref{eq:intermediate-complex-even-bound}.
\end{proof}

\begin{proposition}
\label{prop:intermediate-complex-upper}
For either $X_{d,n}=\mathcal P_d(\ell_r^n(\mathbb C))$ or
$X_{d,n}=\mathcal T_d(\ell_r^n(\mathbb C))$,
\begin{equation*}
 \lim_{n\to\infty}\frac{\|Q_{r,n}\|}{\sqrt{\dim X_{d,n}}}
 =\frac{\Gamma(1+d/2)}{\sqrt{d!}},\quad
 \limsup_{n\to\infty}\frac{\lambda(X_{d,n})}
                               {\sqrt{\dim X_{d,n}}}
 \leq\frac{\Gamma(1+d/2)}{\sqrt{d!}}.
\end{equation*}
For even $d\geq2$, the upper bound is quantitative:
\begin{equation*}
 \frac{\lambda(X_{d,n})}{\sqrt{\dim X_{d,n}}}
 \leq\frac{\Gamma(1+d/2)}{\sqrt{d!}}
       +O_{d,r}\bigl(n^{-(1/2-1/r)}\bigr).
\end{equation*}
\end{proposition}

\begin{proof}
With the normalization \eqref{eq:intermediate-rescaling},
homogeneity and the exact norm formula for $Q_{r,n}$ give
\[
 \frac{\|Q_{r,n}\|}{n^{d/r}M_n^d}
 =\sup_{x\in B_r^n(\mathbb C)}
   \mathbb E\bigg|\sum_{\alpha\in I}
                 (x/M_n)^\alpha\gamma^\alpha\bigg|.
\]
Lemma~\ref{lem:intermediate-complex-flat} approximates the
right-hand side uniformly by
\[
 \frac{\Gamma(1+d/2)}{d!}
   \sup_{x\in B_r^n(\mathbb C)}\frac{\|x\|_2^d}{M_n^d}
 =\frac{\Gamma(1+d/2)}{d!}.
\]
The last equality is attained by the flat unit vector
$n^{-1/r}(1,\ldots,1)$. Since $n^{d/r}M_n^d=n^{d/2}$
and $\dim X_{d,n}=n^d/d!\,(1+O_d(n^{-1}))$, the first limit in the proposition follows.
The projection inequality $\lambda(X_{d,n})\leq\|Q_{r,n}\|$
then gives the second.

For even $d$, \eqref{eq:intermediate-complex-even-bound}
gives, for every $x\in B_r^n$,
\[
 \mathbb E\bigg|\sum_{\alpha\in I}(x/M_n)^\alpha\gamma^\alpha\bigg|
 \leq\frac{\Gamma(1+d/2)}{d!}+\frac1{M_n}.
\]
Inserting this estimate into the exact norm formula and using
the dimension asymptotics proves the rate estimate for even $d$.
\end{proof}

\subsection{Poisson averaging and the complex lower bound}
\label{subsec:intermediate-complex-certificate}

The upper projection is explicit, but there is no minimality theorem
for it on the entire $\ell_r$ ball.  A lower bound therefore
requires a different argument.  In the flat regime the appropriate
bounded function is the complex phase
\[
 \phi(w)=\begin{cases}w^d/|w|^d,&w\ne0,\\0,&w=0.\end{cases}
\]
Put $m_{\mathbb C,d}=\Gamma(1+d/2)$.  As in the real cube proof, an
approximation of a single Fourier coefficient would not be
sufficient: the error must be controlled in $\ell^2$ over all
homogeneous frequencies simultaneously.  The following lemma is
the complex counterpart of Proposition~\ref{prop:cube-moment-vector}.

\begin{lemma}[Complex phase coefficients]
\label{lem:complex-phase-vector}
Let $\gamma=(\gamma_1,\ldots,\gamma_n)$ be the Steinhaus coordinate vector on $\mathbb T^n$ and let
$\Pi_d$ denote the $L^2(\mathbb T^n)$-orthogonal projection
onto the span of the characters $\gamma^\alpha$ with
$\alpha\in\mathbb N_0^n$ and $|\alpha|=d$.
For each fixed $d$ there exists a nondecreasing function
$\omega_d^{\mathbb C}(\delta)\to0$ as $\delta\downarrow0$ such
that, whenever $u\in\mathbb C^n$ satisfies $\|u\|_2=1$,
\begin{equation*}
 \biggl\|\Pi_d\phi\Big(\sum_j u_j\gamma_j\Big)
  -m_{\mathbb C,d}\sum_{|\alpha|=d}
                 \frac{u^\alpha}{\alpha!}\gamma^\alpha\biggr\|_2
 \leq\omega_d^{\mathbb C}(\|u\|_\infty).
\end{equation*}
\end{lemma}

\begin{proof}
Poisson averaging isolates the analytic degree-$d$ component of
the phase and gives its limiting $L^2$ norm.
For a unit vector $u$, put $S_u(w)=\sum_j u_j w_j$ and
$F_u(w)=\phi(S_u(w))$, where $w\in\mathbb T^n$.
Let $\mathcal A_\rho$ be convolution with the product of the
one-variable Poisson kernels
$p_\rho(\zeta)=(1-\rho^2)/|1-\rho\zeta|^2$, where $0<\rho<1$.
On a character $w^\beta$, $\beta\in\mathbb Z^n$, this operator
has multiplier $\rho^{|\beta|_1}$, with
$|\beta|_1=\sum_j|\beta_j|$.

The identity $F_u(e^{it}w)=e^{idt}F_u(w)$ restricts the Fourier
support to $\sum_j\beta_j=d$. On that set
\[
 |\beta|_1=d+2\sum_j(-\beta_j)_+.
\]
The terms with exponent $d$ are exactly the analytic
degree-$d$ frequencies. Parseval and $\|F_u\|_2\leq1$ give
\begin{equation*}
 0\leq \rho^{-d}\langle\mathcal A_\rho F_u,F_u\rangle
       -\|\Pi_d F_u\|_2^2
 \leq\rho^2 .
\end{equation*}
The inner product here and below is linear in its first variable.

To pass to the Gaussian limit, let $\gamma_j$
be independent Steinhaus variables and $\tau_j$ independent
variables with law $p_\rho\,dm$ on $\mathbb T$, where $m$ is Haar
probability measure. Take the two families to be independent and set
$\widetilde\gamma_j=\gamma_j\tau_j$.
Then $\mathbb E\widetilde\gamma_j\overline{\gamma_j}=\rho$,
and both coordinates are Steinhaus. Since the Poisson kernel is
invariant under inversion on $\mathbb T$, conditioning on
$\gamma$ gives
\[
 \langle\mathcal A_\rho F_u,F_u\rangle
 =\mathbb E\bigl[\phi(S_u(\widetilde\gamma))
 \overline{\phi(S_u(\gamma))}\bigr].
\]
For fixed $\rho$, the four-dimensional Lindeberg theorem gives
\[
 (S_u(\gamma),S_u(\widetilde\gamma))
 \Longrightarrow (Z,Z_\rho),\quad Z_\rho=\rho Z+\sqrt{1-\rho^2}\,Z',
\]
along every sequence of unit vectors with $\|u\|_\infty\to0$.
Here $Z,Z'$ are independent standard circular Gaussians.
Indeed, each summand in the pair is bounded by $\sqrt2|u_j|$,
the two total complex variances are one, and their covariance is
$\rho$. All covariances without conjugation vanish by common
rotation invariance. The phase product is bounded and continuous
away from the two zero-coordinate sets, which have Gaussian measure
zero. Thus the correlation converges to
$C_d(\rho)=\mathbb E[\phi(Z_\rho)\overline{\phi(Z)}]$.

To compute the leading term of $C_d(\rho)$, put $b=1-\rho^2$.
The joint density at $(z,w)$ is
$(\pi^2 b)^{-1}\exp(-(|z|^2+|w|^2-2\rho\operatorname{Re}(z\overline w))/b)$.
In polar coordinates with radii $r,s$ and angle difference $\vartheta$,
the angular integral selects the terms of
$\exp(t e^{i\vartheta}+t e^{-i\vartheta})$ with frequency $-d$,
where $t=\rho rs/b$. Its normalized value is
$\sum_{k\geq0}t^{d+2k}/(k!(k+d)!)$.
The angular expansion is absolutely convergent, and the resulting
radial terms are nonnegative. Integrating them using
$\int_0^\infty r^{d+2k+1}e^{-r^2/b}\,dr
 =b^{k+d/2+1}\Gamma(k+1+d/2)/2$ gives
\[
 \rho^{-d}C_d(\rho)
 =(1-\rho^2)\sum_{k\geq0}
 \frac{\Gamma(k+1+d/2)^2}{k!(k+d)!}\rho^{2k}.
\]
Each coefficient is at most one by Cauchy--Schwarz in the Gamma
integral. In particular,
$\rho^{-d}C_d(\rho)\to m_{\mathbb C,d}^2/d!$ as $\rho\downarrow0$.
In the preceding two-sided estimate, first let $\|u\|_\infty\to0$
with $\rho$ fixed, then let $\rho\downarrow0$. This gives
$\|\Pi_d F_u\|_2^2\to m_{\mathbb C,d}^2/d!$.

To recover the coefficient vector from its norm and pairing, put
$q_u=S_u^d/d!$. By Lemma~\ref{lem:uniform-gaussian-expectation},
applied to the absolute moments of orders $d$ and $2d$,
\[
 \|q_u\|_2^2\longrightarrow\frac1{d!},
 \quad
 \langle F_u,q_u\rangle
 =\frac{\mathbb E|S_u|^d}{d!}
 \longrightarrow\frac{m_{\mathbb C,d}}{d!}.
\]
Since $\Pi_d q_u=q_u$, these limits and the limit for
$\|\Pi_d F_u\|_2^2$ give
$\|\Pi_d F_u-m_{\mathbb C,d}q_u\|_2\to0$ by expanding the square.
The multinomial formula for $q_u$ now gives the vector in the statement of Lemma~\ref{lem:complex-phase-vector}. The argument holds along every
sequence with $\|u\|_\infty\to0$. Taking the supremum of the
errors over unit vectors with $\|u\|_\infty\leq\delta$ therefore
gives the required modulus. This supremum is finite by the
Steinhaus moment bound used in the proof of
Lemma~\ref{lem:intermediate-complex-flat}.
\end{proof}

As in the real case, we now use the coefficient-vector estimate
in a direct $L^2$ pairing. The error is controlled by the
analytic hypercontractive inequality, so no exact correction
of the Fourier moments is needed.

\begin{theorem}
\label{thm:intermediate-complex-lower}
Fix $d\geq1$ and $2<r<\infty$. For
$X_{d,n}=\mathcal P_d(\ell_r^n(\mathbb C))$ or
$X_{d,n}=\mathcal T_d(\ell_r^n(\mathbb C))$,
\begin{equation*}
 \liminf_{n\to\infty}\frac{\lambda(X_{d,n})}
                             {\sqrt{\dim X_{d,n}}}
 \geq\frac{\Gamma(1+d/2)}{\sqrt{d!}}.
\end{equation*}
\end{theorem}

\begin{proof}
On the full homogeneous space define the diagonal operator
\begin{equation}\label{eq:intermediate-complex-operator}
 U\bigg(\sum_{|\alpha|=d}c_\alpha x^\alpha\bigg)
 =\sum_{|\alpha|=d}\frac{c_\alpha}{\alpha!}x^\alpha,
 \quad \operatorname{tr}U
 =\sum_{|\alpha|=d}\frac1{\alpha!}=\frac{n^d}{d!}.
\end{equation}
The restriction of $U$ to the tetrahedral subspace is the
identity. We write $\|f\|_p$ for the $L^p$-norm of the
restriction of $f$ to $\mathbb T^n$.
Weissler's analytic hypercontractivity \cite{Weissler}
, tensorized from the circle to the product torus by
Fubini and Minkowski's integral inequality, gives
$\|f\|_4\leq 2^{d/2}\|f\|_2$; interpolation between $L^1$
and $L^4$ therefore yields
\[
 \|f\|_2\leq\|f\|_1^{1/3}\|f\|_4^{2/3},
 \quad \|f\|_2\leq 2^d\|f\|_1.
\]

For $u\in\mathbb C^n$ with $\|u\|_2=1$, put
\[
 H_u(\gamma)=m_{\mathbb C,d}\sum_{|\alpha|=d}
                 \frac{u^\alpha}{\alpha!}\gamma^\alpha
             =\frac{m_{\mathbb C,d}}{d!}S_u^d,
 \quad S_u=\sum_{j=1}^n u_j\gamma_j.
\]
Fourier orthogonality gives the exact pairing identity
\[
 m_{\mathbb C,d}(Uf)(u)
 =\mathbb E_\gamma[f(\gamma)\overline{H_{\overline u}(\gamma)}].
\]
Since $f$ belongs to the range of $\Pi_d$, Lemma~\ref{lem:complex-phase-vector}
and $|\phi|\leq1$ give
\begin{align*}
 m_{\mathbb C,d}|(Uf)(u)|
 &\leq\left|\mathbb E_\gamma
       [f(\gamma)\overline{\phi(S_{\overline u})}]\right|
       +\|f\|_2\,\omega_d^{\mathbb C}(\|u\|_\infty)\\
 &\leq\bigl(1+2^d\omega_d^{\mathbb C}(\|u\|_\infty)\bigr)
       \|f\|_1.
\end{align*}
Thus we obtain a sharp domination estimate for flat unit vectors
without changing the certifying operator or correcting any moments.

To pass from unit vectors to the entire ball, we also use the
crude estimate, valid for every $v\in\mathbb C^n$,
\begin{align*}
 |(Uf)(v)|
 \leq\|f\|_2
       \bigg(\sum_{|\alpha|=d}
                    \frac{|v|^{2\alpha}}{(\alpha!)^2}\bigg)^{1/2}
 \leq\frac{2^d}{\sqrt{d!}}\|v\|_2^d\|f\|_1,
\end{align*}
where we used $\sum_{|\alpha|=d}|v|^{2\alpha}/\alpha!
=\|v\|_2^{2d}/d!$.

As in the proof of Proposition~\ref{prop:intermediate-complex-upper},
put $v=x/M_n$ for $x\in B_r^n(\mathbb C)$.
Then $\|v\|_2\leq1$ and $\|v\|_\infty\leq M_n^{-1}$.
If $\|v\|_2\leq M_n^{-1/2}$, the crude estimate gives
$|(Uf)(v)|\leq (2^d/\sqrt{d!})M_n^{-d/2}\|f\|_1$.
Otherwise, writing $v=\|v\|_2u$, we have
$\|u\|_\infty\leq M_n^{-1/2}$, and the unit-vector estimate
and homogeneity give
\[
 |(Uf)(v)|\leq\frac{1+2^d\omega_d^{\mathbb C}(M_n^{-1/2})}
                    {m_{\mathbb C,d}}\|f\|_1.
\]
Since $M_n\to\infty$, these bounds yield
\[
 \|Uf\|_{B_r^n}\leq\frac{M_n^d}{m_{\mathbb C,d}}
                        (1+o_{d,r}(1))\|f\|_1,
\]
uniformly in $f$.

Let $\tau_r$ be the law of $n^{-1/r}\gamma$ on the $\ell_r$ ball.
By homogeneity, $\|f\|_1=n^{d/r}\int|f|\,d\tau_r$. Hence
\[
 \|Uf\|_{B_r^n}
 \leq\frac{n^{d/r}M_n^d}{m_{\mathbb C,d}}(1+o_{d,r}(1))
            \int|f|\,d\tau_r
 =\frac{n^{d/2}}{m_{\mathbb C,d}}(1+o_{d,r}(1))
            \int|f|\,d\tau_r.
\]
Lemma~\ref{lem:trace-domination} and
\eqref{eq:intermediate-complex-operator} yield
\[
 \lambda(\mathcal P_d(\ell_r^n(\mathbb C)))
 \geq\frac{m_{\mathbb C,d}}{d!}\,n^{d/2}(1-o_{d,r}(1)).
\]
For the tetrahedral subspace the same domination inequality holds,
while $U$ acts as the identity and its trace equals $\binom nd$.
This gives the same leading lower bound. Dividing by the square
root of the respective dimension completes the proof.
\end{proof}

The estimate has a local interpretation. For unit vectors $u$ with
$\|u\|_\infty\to0$, the norm of the functional $f\mapsto(Uf)(u)$
with respect to $\|f\|_{L^1(\mathbb T^n)}$ tends to
$1/m_{\mathbb C,d}$ on either polynomial space. The phase pairing
gives the upper bound. For the lower bound take the tetrahedral
polynomial $f(\gamma)=\sum_{|A|=d}\overline{u_A}\gamma_A$, where
$u_A=\prod_{j\in A}u_j$. Then $Uf=f$ and
$f(u)=e_d(|u|^2)\to1/d!$ by Lemma~\ref{lem:collision}
(with equality for $d=1$), while $\|f\|_1\to m_{\mathbb C,d}/d!$ by
Lemma~\ref{lem:intermediate-complex-flat}.

\subsection{The real upper bound: Walsh projection and completion}
\label{subsec:intermediate-real-upper}

The real counterpart of the scaled-torus projection is the
Walsh projection $Q_{r,n}$ from \eqref{eq:walsh-projection}.
Its range is the tetrahedral space and, by
Lemma~\ref{lem:walsh-projection}, its norm is
\begin{equation*}
 \|Q_{r,n}\|=n^{d/r}
 \sup_{x\in B_r^n(\mathbb R)}
 \mathbb E_\varepsilon
 \bigg|\sum_{|A|=d}x_A\varepsilon_A\bigg|.
\end{equation*}
We first establish the counterpart of
\eqref{eq:intermediate-complex-clt} using the Hermite--Walsh
approximation from the cube section. For a Euclidean unit vector
$u$, Lemma~\ref{lem:cube-rademacher-hermite} and
Lemma~\ref{lem:uniform-gaussian-expectation}, applied to
$\Phi(t)=|\mathrm{He}_d(t)|$, give
\[
 \mathbb E_\varepsilon\bigg|\sum_{|A|=d}u_A\varepsilon_A\bigg|
 =\frac{\mathbb E|\mathrm{He}_d(G)|}{d!}+o_d(1),
 \quad \|u\|_\infty\to0,
\]
uniformly in the dimension. By Walsh orthogonality, the
left-hand side is at most $1/\sqrt{d!}$ on the unit sphere.
Consequently \eqref{eq:intermediate-homogeneous-transfer} yields
\begin{equation}\label{eq:intermediate-real-flat-upper}
 \lim_{\delta\downarrow0}
\sup_{\substack{n\geq d,\ v\in\mathbb R^n\;:\\
\|v\|_2\leq1,\ \|v\|_\infty\leq\delta}} \bigg|\mathbb E_\varepsilon\bigg|
\sum_{|A|=d}v_A\varepsilon_A\bigg|-\frac{\mathbb E|\mathrm{He}_d(G)|}{d!}\|v\|_2^d\bigg|=0.
\end{equation}

\begin{proposition}
\label{prop:intermediate-real-upper}
For each fixed $d\geq1$ and $2<r<\infty$,
\begin{equation*}
 \|Q_{r,n}\|
 =\frac{\mathbb E|\mathrm{He}_d(G)|}{d!}
     n^{d/2}(1+o_{d,r}(1)).
\end{equation*}
Moreover,
\begin{equation*}
\lambda(\mathcal P_d(\ell_r^n(\mathbb R))) \leq\frac{\mathbb E|\mathrm{He}_d(G)|}{d!}
n^{d/2}(1+o_{d,r}(1)).
\end{equation*}
\end{proposition}

\begin{proof}
With the same normalization \eqref{eq:intermediate-rescaling}
as in the complex case, homogeneity and the exact norm formula for $Q_{r,n}$ give
\[
 \frac{\|Q_{r,n}\|}{n^{d/r}M_n^d}
 =\sup_{x\in B_r^n(\mathbb R)}
   \mathbb E_\varepsilon\bigg|\sum_{|A|=d}
                     (x/M_n)_A\varepsilon_A\bigg|.
\]
By \eqref{eq:intermediate-real-flat-upper}, the right-hand side
is
\[
 \frac{\mathbb E|\mathrm{He}_d(G)|}{d!}
 \sup_{x\in B_r^n(\mathbb R)}\frac{\|x\|_2^d}{M_n^d}
 +o_{d,r}(1)
 =\frac{\mathbb E|\mathrm{He}_d(G)|}{d!}+o_{d,r}(1).
\]
Since $n^{d/r}M_n^d=n^{d/2}$, this proves the upper bound for the tetrahedral space. Finally,
Proposition~\ref{prop:real-complement} gives
\[
 \lambda(\mathcal P_d(\ell_r^n(\mathbb R)))
 \leq\|Q_{r,n}\|+O_d(n^{(d-1)/2}),
\]
and the complementary term is $o(n^{d/2})$. This proves the upper bound for the full homogeneous space.
\end{proof}

\subsection{The real lower bound: transferring the Hermite certificate}
\label{subsec:intermediate-real-lower}

The Hermite--Walsh certificate from the cube transfers to the
intermediate balls: only the bounds on the Euclidean mass and
on individual coordinates need to be adapted.

\begin{theorem}
\label{thm:intermediate-real-lower}
For each fixed $d\geq1$, $2<r<\infty$, and either
$X_{d,n}=\mathcal P_d(\ell_r^n(\mathbb R))$ or
$X_{d,n}=\mathcal T_d(\ell_r^n(\mathbb R))$,
\begin{equation*}
 \liminf_{n\to\infty}\frac{\lambda(X_{d,n})}
                             {\sqrt{\dim X_{d,n}}}
 \geq\frac{\mathbb E|\mathrm{He}_d(G)|}{\sqrt{d!}}.
\end{equation*}
\end{theorem}

\begin{proof}
The case $d=1$ is included: in that case $U_n$ is the identity,
$\mathcal I_1=\{1\}$, and $m_1=\mathbb E|G|$.
We reuse the algebraic operator $U_n$ from
\eqref{eq:cube-U-def}, with exactly the same trace
\eqref{eq:cube-trace}. For $x\in B_r^n(\mathbb R)$,
put $\sigma=\|x\|_2$ and $u=x/\sigma$ if $x\ne0$.
Equation \eqref{eq:cube-direct-identity} continues to hold,
because it is an identity between polynomials and Walsh
coefficients, independent of the norm of the ambient ball.

Write $M_n=n^{1/2-1/r}\to\infty$. If
$\sigma\leq\sqrt{M_n}$, apply the coarse estimate
\eqref{eq:cube-direct-coarse}. Otherwise
$\|u\|_\infty\leq1/\sigma<M_n^{-1/2}$, as
$\|x\|_\infty\leq1$, and apply the flat estimate
\eqref{eq:cube-direct-pairing}. Since $\sigma\leq M_n$,
we obtain uniformly for $x$ and $f$
\begin{align*}
 \|U_nf\|_{B_r^n}
 &\leq\frac{M_n^d}{m_d}
 \left(1+3^d\omega_d(M_n^{-1/2})+3^dM_n^{-d/2}\right)
 \mathbb E_\varepsilon|f(\varepsilon)|\\
 &=\frac{n^{d/2}}{m_d}(1+o_{d,r}(1))
      \int|f|\,d\tau_r,
\end{align*}
where $\tau_r$ is uniform measure on the scaled vertices
$n^{-1/r}\{-1,1\}^n$; the equality uses the $d$-homogeneity
of $f$ and $n^{d/r}M_n^d=n^{d/2}$.

Trace domination and \eqref{eq:cube-trace} yield the lower bound
for the full homogeneous space. On the tetrahedral subspace
$U_n$ is the identity, and its trace is $\binom nd$; the same
domination estimate applies. Since both dimensions are
asymptotic to $n^d/d!$, we obtain the asserted lower bound.
\end{proof}

\subsection{Completion of the main theorem}
\label{subsec:main-completion}

\begin{proof}[Proof of Theorem~\ref{thm:main}]
The cases $r=\infty$ are Theorems~\ref{thm:polydisc}
and \ref{thm:real-cube-complete}. At $r=2$, the full homogeneous
results are  the classical Ryll--Wojtaszczyk formula
and the real spherical limit recovered above, namely
\eqref{eq:euclidean-complex-full} and
\eqref{eq:euclidean-real-full-limit}; the tetrahedral result is
Theorem~\ref{thm:euclidean-tetra}.  Finally, when
$2<r<\infty$, the complex upper and lower bounds are
Proposition~\ref{prop:intermediate-complex-upper} and
Theorem~\ref{thm:intermediate-complex-lower}, and the real
ones are Proposition~\ref{prop:intermediate-real-upper} and
Theorem~\ref{thm:intermediate-real-lower}.  In each case the
upper and lower limits agree with the value in
\eqref{eq:constants}.  Together with the dimension asymptotics \eqref{eq:dimensions},
this proves the leading-order formula \eqref{eq:leading-order}.
The dimension-normalized limit \eqref{eq:main-limit} follows.
\end{proof}

\begin{corollary}
\label{cor:tetrahedral-summing}
For every fixed $d\geq1$, $2\leq r\leq\infty$, and
$\mathbb K\in\{\mathbb R,\mathbb C\}$, let
$X_{d,n}=\mathcal T_d(\ell_r^n(\mathbb K))$. Then
\[
 \lim_{n\to\infty}
 \frac{\pi_1(\operatorname{id}_{X_{d,n}})}{\sqrt{\binom nd}}
 =\frac{1}{c_{\mathbb K,d}}.
\]
\end{corollary}

\begin{proof}
The sign- or phase-permutation action on the squarefree monomial
basis has scalar commutant, as observed in
Section~\ref{subsec:euclidean-random-pairs}. The identity
\eqref{eq:garling-gordon-identity} gives the assertion immediately
from Theorem~\ref{thm:main}.
\end{proof}

\subsection{A geometric afterword: other symmetric sequence norms}
\label{subsec:admissible-symmetric-norms}

The arguments for $2<r<\infty$ reveal a slightly wider range of
application without requiring a theory of projections on arbitrary
symmetric sequence spaces.  We record the precise geometric
conditions, retaining our two polynomial families and fixed degree.
For each $n$, let $E_n$ be $\mathbb K^n$ with a norm invariant under
coordinate permutations and independent coordinate signs or phases,
and normalized by $\|e_j\|_{E_n}=1$.  Set
\[
 a_n=\|(1,\ldots,1)\|_{E_n},\quad
 M_n=\max_{\|x\|_{E_n}\leq1}\|x\|_2.
\]
The unit ball contains $a_n^{-1}\{-1,1\}^n$ in the real case and
$a_n^{-1}\mathbb T^n$ in the complex case.  Unconditionality also
implies $\|x\|_\infty\leq\|x\|_{E_n}$, and testing the flat vector
gives $a_nM_n\geq\sqrt n$.

\begin{corollary}
\label{cor:symmetric-sequence-extension}
Suppose
\begin{equation}\label{eq:symmetric-geometry}
 M_n\longrightarrow\infty,
 \quad \frac{a_nM_n}{\sqrt n}\longrightarrow1.
\end{equation}
For either $\mathbb K=\mathbb R$ or $\mathbb K=\mathbb C$, every fixed
$d\geq1$, and $X_{d,n}=\mathcal P_d(E_n)$ or
$X_{d,n}=\mathcal T_d(E_n)$, one has
\[
 \lim_{n\to\infty}
 \frac{\lambda(X_{d,n})}{\sqrt{\dim X_{d,n}}}
 =c_{\mathbb K,d}.
\]
No compatibility between the norms $E_n$ as $n$ varies is required.
\end{corollary}

\begin{proof}
Let $B_n$ be the unit ball of $E_n$, and use the probability
measure $\tau_n$ given by the law of $a_n^{-1}\varepsilon$
or $a_n^{-1}\gamma$, according to the scalar field.
For the Fourier and Walsh projections, use the formulas
\eqref{eq:intermediate-complex-projection} and
\eqref{eq:walsh-projection}, respectively, with sampling radius
$a_n^{-1}$ and prefactor $a_n^d$. Orthogonality again makes these
projections onto the chosen complex space or the real tetrahedral
space. Put $v=x/M_n$ for $x\in B_n$.
Then
\[
 \|v\|_2\leq1,\quad \|v\|_\infty\leq M_n^{-1}\longrightarrow0.
\]
The uniform comparisons \eqref{eq:intermediate-complex-clt}
and \eqref{eq:intermediate-real-flat-upper} therefore bound
the explicit Fourier and Walsh projections by
\[
 \frac{(a_nM_n)^d}{d!}
 \bigl(m_{\mathbb K,d}+o_d(1)\bigr),
 \quad
 m_{\mathbb R,d}=\mathbb E|\mathrm{He}_d(G)|,
 \quad m_{\mathbb C,d}=\Gamma(1+d/2).
\]
In the real full homogeneous space, the same sign-group
spectral separation as in Proposition~\ref{prop:real-complement}
adds a mutually annihilating projection onto the non-tetrahedral
monomials, of norm $O_d(n^{(d-1)/2})$.  This error is
$o(n^{d/2})$.

For the lower bounds, neither certifying operator changes:
use the diagonal complex operator in
\eqref{eq:intermediate-complex-operator} and the real
Hermite--Walsh operator in \eqref{eq:cube-U-def}.
Their traces are $n^d/d!$ and
$\binom nd+O_d(n^{d-1})$, respectively, and their restrictions
to the tetrahedral spaces are the identity.
Write $\|f\|_1$ for the integral of $|f|$ on the unscaled
torus or vertex group, so $\|f\|_1=a_n^d\int_{B_n}|f|\,d\tau_n$.
In the real case the exact identity
\eqref{eq:cube-direct-identity} and the two estimates
\eqref{eq:cube-direct-pairing}, \eqref{eq:cube-direct-coarse}
give, for a unit vector $u$,
\begin{align*}
 m_{\mathbb R,d}|U_nf(u)|&\leq
 \bigl(1+3^d\omega_d(\|u\|_\infty)\bigr)\|f\|_1,\\
 m_{\mathbb R,d}|U_nf(u)|&\leq3^d\|f\|_1.
\end{align*}
In the complex case the exact pairing of the diagonal operator
with $H_{\bar u}$ and Lemma~\ref{lem:complex-phase-vector},
as in Theorem~\ref{thm:intermediate-complex-lower}, give
\begin{align*}
 m_{\mathbb C,d}|Uf(u)|&\leq
 \bigl(1+2^d\omega_d^{\mathbb C}(\|u\|_\infty)\bigr)\|f\|_1,\\
 |Uf(u)|&\leq\frac{2^d}{\sqrt{d!}}\|f\|_1.
\end{align*}
Both operators are homogeneous of degree $d$ in their evaluation
variable. If $v=x/M_n$ satisfies $\|v\|_2\leq M_n^{-1/2}$,
the coarse estimates bound either operator at $v$ by
$C_d M_n^{-d/2}\|f\|_1$. Otherwise
$u=v/\|v\|_2$ satisfies $\|u\|_\infty\leq M_n^{-1/2}$,
and the flat estimates and $\|v\|_2\leq1$ give the bound
$(1+o_d(1))\|f\|_1/m_{\mathbb K,d}$.
Rescaling by $M_n^d$ and using homogeneity on the sampling set,
we obtain in either case, denoting the appropriate operator by $A$,
\[
 \|Af\|_{C(B_n)}\leq\frac{(a_nM_n)^d}{m_{\mathbb K,d}}
       (1+o_d(1))\int_{B_n}|f|\,d\tau_n.
\]
Lemma~\ref{lem:trace-domination} now gives the lower bounds.
Thus the leading estimates take the respective forms
\[
\begin{aligned}
 \text{upper: }&\frac{m_{\mathbb K,d}}{d!}(a_nM_n)^d(1+o(1)),\\
 \text{lower: }&\frac{m_{\mathbb K,d}}{d!}
                       \frac{n^d}{(a_nM_n)^d}(1-o(1)).
\end{aligned}
\]
The second condition in \eqref{eq:symmetric-geometry}, together
with $\dim X_{d,n}\sim n^d/d!$, makes both expressions equal to
$c_{\mathbb K,d}\sqrt{\dim X_{d,n}}(1+o(1))$.
\end{proof}

In particular, the endpoint $r=\infty$ also satisfies
\eqref{eq:symmetric-geometry}, with $a_n=1$ and $M_n=\sqrt n$.
Thus this corollary gives another derivation of the four cube and
polydisc limits; the earlier sections retain their role as the
basic models for the projection and certificate constructions.

 The second condition in \eqref{eq:symmetric-geometry}
is the dual counterpart of the Euclidean comparison in our work on
invariant matrix spaces \cite[Theorem~5.2]{DefantMastyloMatrix}.
Indeed, writing $E_n'$ for the dual sequence norm, we have
$\|(1,\ldots,1)\|_{E_n'}=n/a_n$ and
$\|\operatorname{id}:\ell_2^n\to E_n'\|=M_n$.
Thus the comparison parameter $r_{E_n'}$ of that paper is precisely
$a_nM_n/\sqrt n$.

The conclusion of Corollary~\ref{cor:tetrahedral-summing} also
holds for $X_{d,n}=\mathcal T_d(E_n)$ under the hypotheses of
Corollary~\ref{cor:symmetric-sequence-extension}, since the same
sign- or phase-permutation action has scalar commutant.

A sufficient condition for the second assumption in
\eqref{eq:symmetric-geometry} is that each $E_n$ be
$2$-convex with constant one, meaning that for arbitrary
finite families of vectors $x^{(j)}$,
\[
 \bigg\|\bigg(\sum_j |x^{(j)}|^2\bigg)^{1/2}\bigg\|_{E_n}
\leq \bigg(\sum_j \|x^{(j)}\|_{E_n}^2\bigg)^{1/2}.
\]
Indeed, this assumption yields the exact identity
$a_nM_n=\sqrt n$ for every $n$.
Apply this inequality to all coordinate permutations of a vector,
scaled by the square root of their number.  Symmetry yields
$\frac{a_n}{\sqrt n}\|x\|_2\leq\|x\|_{E_n}$.
The flat vector gives equality for the maximal Euclidean radius;
thus $M_n=\sqrt n/a_n$.  It is therefore enough, in this class,
that $a_n/\sqrt n\to0$.

For example, this includes not only the fixed $\ell_r^n$ norms
with $r>2$, but also $\ell_{r_n}^n$ when
$\bigl(\frac12-\frac1{r_n}\bigr)\log n\to\infty$, and the normalized
symmetric norms
\[
 \|x\|_{E_n}=\max\{\|x\|_r,n^{-\beta}\|x\|_2\},
 \quad 2<r<\infty,\quad 0<\beta<\frac12-\frac1r.
\]
In the latter example $a_n=n^{1/2-\beta}$ and $M_n=n^\beta$.
These are sufficient conditions for the two polynomial families,
not a characterization of all symmetric norms with the same
asymptotic projection constants. For a general symmetric norm,
$a_n/\sqrt n\to0$ alone need not imply the second condition in
\eqref{eq:symmetric-geometry}. To see this, consider the
Marcinkiewicz-type norm
\[
 \|x\|_{E_n}=\max_{1\leq k\leq n}
 k^{-3/4}\sum_{j=1}^k x_j^*,
\]
where $x_1^*\geq\cdots\geq x_n^*$ is the decreasing
rearrangement of the absolute coordinate values. This is a
symmetric norm with $\|e_j\|_{E_n}=1$ and $a_n=n^{1/4}$.
Put $b_j=j^{3/4}-(j-1)^{3/4}$. The sequence $(b_j)$ is
decreasing, its partial sums equal $k^{3/4}$, and hence
$\|b\|_{E_n}=1$. Conversely, for $\|x\|_{E_n}\leq1$,
Abel summation, followed by Cauchy--Schwarz, gives
\[
 \begin{aligned}
 \sum_{j=1}^n(x_j^*)^2
 &=\sum_{k=1}^n(x_k^*-x_{k+1}^*)
                  \sum_{j=1}^k x_j^*\quad(x_{n+1}^*=0)\\
 &\leq\sum_{k=1}^n(x_k^*-x_{k+1}^*)k^{3/4}
 =\sum_{j=1}^n x_j^* b_j
 \leq\|x\|_2\|b\|_2.
 \end{aligned}
\]
Thus $M_n=\|b\|_2$. Since
$b_j\sim\frac34j^{-1/4}$, we have
$M_n^2\sim\frac98\sqrt n$. Consequently,
\[
 \frac{a_n}{\sqrt n}\longrightarrow0,
 \quad
 \frac{a_nM_n}{\sqrt n}
 \longrightarrow\sqrt{\frac98}=
 \frac{3}{2\sqrt2}>1.
\]
This illustrates why the second geometric condition is needed
for the sharp comparison used in our argument.

\smallskip\noindent
\textbf{Applications via Banach--Mazur distances.}
The full homogeneous spaces also admit a transfer principle for
Banach--Mazur comparisons with Hilbert spaces, without symmetry
assumptions on the underlying norms. More generally, let $j\colon X\to Y$ and $q\colon Y\to X$ be linear
maps with $qj=\operatorname{id}_X$. Then $\mathcal P_d(X) \ni P\mapsto P\circ q$ embeds
$\mathcal P_d(X)$ into $\mathcal P_d(Y)$, the map $\mathcal P_d(Y)\ni Q\mapsto Q\circ j$ is a
left inverse of this embedding, and their norms are at most $\|q\|^d$ and
$\|j\|^d$, respectively. Here we use the standard fact that if
$BA=\operatorname{id}_E$, where $A\colon E\to F$ and $B\colon F\to E$, then
$\lambda(E)\leq\|A\|\|B\|\lambda(F)$. This yields the estimate
\[
\lambda(\mathcal P_d(X))\leq(\|j\|\|q\|)^d\lambda(\mathcal P_d(Y)),
\]
and, if $\mathcal P_d(Y)$ has enough symmetries, Proposition~\ref{prop:reverse}
gives the reverse estimate
\[
\lambda(\mathcal P_d(X))\geq(\|j\|\|q\|)^{-d}\,
\frac{\dim\mathcal P_d(X)}{\dim\mathcal P_d(Y)}\,\lambda(\mathcal P_d(Y)).
\]
In the applications below, $X$ and $Y$ have the same dimension and
$q=j^{-1}$, so both bounds follow from the first one by exchanging the
roles of $X$ and $Y$.

\begin{proposition}[Applications of Euclidean comparison]
\label{prop:banach-mazur-applications}
Fix $d\geq1$.
\begin{enumerate}
\item[(i)] If $X$ is a fixed $B$-convex Banach space over
$\mathbb K$, then $\lambda(\mathcal P_d(Y))\to\infty$ uniformly
over its $k$-dimensional subspaces $Y$ as $k\to\infty$.
\item[(ii)] Let $X_k$ be a $k$-dimensional complex Banach space
isometric to a quotient of a subspace of the Schatten class
$S_{r_k}$, where $1<r_k<\infty$. If
$|1/r_k-1/2|\log k\to0$, then
\[
 \lim_{k\to\infty}\frac{\lambda(\mathcal P_d(X_k))}
                         {\sqrt{\dim\mathcal P_d(X_k)}}
 =c_{\mathbb C,d}.
\]
\end{enumerate}
\end{proposition}

\begin{proof}
 Apply the observation preceding the proposition to
isomorphisms $j\colon X_k\to\ell_2^k(\mathbb K)$ with $q=j^{-1}$, in
both directions, and take the infimum over all such isomorphisms.
Consequently, with
$\Delta_k=d_{\rm BM}(X_k,\ell_2^k(\mathbb K))$,
\begin{equation}\label{eq:banach-mazur-polynomial-transfer}
 \Delta_k^{-d}\lambda(\mathcal P_d(\ell_2^k(\mathbb K)))
 \leq\lambda(\mathcal P_d(X_k))
 \leq\Delta_k^d\lambda(\mathcal P_d(\ell_2^k(\mathbb K))).
\end{equation}
In particular, distances tending to one transfer the normalized Hilbert limit.

For (i), the Milman--Wolfson theorem \cite{MilmanWolfson} says
that real finite-dimensional spaces with Euclidean distance
bounded below by a fixed positive multiple of the square root
of the dimension contain uniformly isomorphic copies of
$\ell_1^j$ with $j$ tending to infinity with the dimension.
Since $B$-convexity precludes such copies in a fixed space, the
Euclidean distances of its $k$-dimensional subspaces are bounded
uniformly by $\omega(k)=o(\sqrt k)$. In the complex case apply
the real statement to the underlying real space of dimension $2k$;
averaging the squared real Euclidean norm at $x$ and $ix$
produces a complex Hilbert norm with the same comparison bounds.
Hence the complex distances satisfy the same $o(\sqrt k)$ estimate.
The lower bound in \eqref{eq:banach-mazur-polynomial-transfer}
and Theorem~\ref{thm:main} show that the projection constants
are bounded below uniformly by a quantity of order
$(\sqrt k/\omega(k))^d$, which tends to infinity.

For (ii), Tomczak--Jaegermann's theorem
\cite[Corollary~2.10]{TomczakJaegermannSchatten} gives, for a
$k$-dimensional isometric subquotient of $S_p$ with $1<p<\infty$,
the estimate $d_{\rm BM}(X_k,\ell_2^k(\mathbb C))\leq
k^{|1/p-1/2|}$. Thus the hypothesis with $p=r_k$ yields
$1\leq\Delta_k\leq\exp(|1/r_k-1/2|\log k)\to1$.
The two-sided comparison
\eqref{eq:banach-mazur-polynomial-transfer} and
Theorem~\ref{thm:main} give the asserted limit.
\end{proof}

The preceding Schatten-class application illustrates a general
mechanism: asymptotically Euclidean spaces inherit the normalized
Hilbert-space limit. A further class of examples is provided by complex
interpolation.  Let $E_m$ be an arbitrary complex $m$-dimensional
Banach space. By John's theorem (see \cite[III.B, p.~116, Corollary~9]{WojtaszczykBook}) there is
a Hilbert norm $H_m$ on the same vector space such that
$\|\operatorname{id}\colon H_m\to E_m\|\,\|\operatorname{id}\colon E_m\to H_m\|\leq\sqrt m$.
Interpolating the identity maps between the couples $(H_m,E_m)$ and
$(H_m,H_m)$ in both directions, and using that the complex method is
an exact interpolation functor of exponent~$\theta$
\cite[Theorem~4.1.2]{BerghLofstrom}, we obtain
\[
 d_{\rm BM}\bigl([H_m,E_m]_\theta,\ell_2^m(\mathbb C)\bigr)\leq m^{\theta/2},
 \quad 0<\theta<1.
\]
Consequently, if $m_n\to\infty$ and $\theta_n\log m_n\to0$, then
\eqref{eq:banach-mazur-polynomial-transfer} and Theorem~\ref{thm:main}
show that, for every fixed $d\geq1$, the spaces
$Z_n=[H_{m_n},E_{m_n}]_{\theta_n}$ satisfy
\[
 \lim_{n\to\infty}
 \frac{\lambda(\mathcal P_d(Z_n))}{\sqrt{\dim\mathcal P_d(Z_n)}}
 =c_{\mathbb C,d},
\]
whatever the spaces $E_m$ are; for example, one may take
$\theta_n=1/(n+1)$ and $m_n=\lfloor e^{\sqrt{n+1}}\rfloor$.
The common limit thus reflects the fact that these interpolation
spaces are asymptotically Euclidean.

\section*{Acknowledgment of the use of artificial intelligence}

This work builds on ideas, methods, and techniques developed by
the authors over many years of mathematical research. In preparing
the present paper, we made extensive and sustained use of AI systems,
in particular Astra (OpenAI) and Claude Fable (Anthropic). These
interactions contributed to the development of several new technical
ideas, proof strategies, and mathematical arguments. The authors have carefully examined and verified the resulting
arguments and assume full responsibility for the correctness and
mathematical content of the paper.

\end{document}